\documentclass[12pt]{article}
\usepackage{amsmath,amssymb}
\usepackage{mathtools}
\usepackage{amsthm}
\usepackage[all]{xy}
\usepackage{enumitem}
\setlist[enumerate,1]{label=(\arabic*), font=\normalfont}
\usepackage[top=25mm,bottom=25mm,left=20mm,right=20mm]{geometry}
\newcommand{\Fp}{\mathbf{F}_p}
\newcommand{\frakm}{\mathfrak{m}}
\newcommand{\calO}{\mathcal{O}}
\newcommand{\frakp}{\mathfrak{p}}
\newcommand{\Q}{\mathbf{Q}}
\newcommand{\frakq}{\mathfrak{q}}
\newcommand{\Z}{\mathbf{Z}}
\theoremstyle{plain}
\newtheorem{definition}{Definition}
\newtheorem{thm}[definition]{Theorem}
\newtheorem{prop}[definition]{Proposition}
\newtheorem{lemma}[definition]{Lemma}
\newtheorem{remark}[definition]{Remark}
\newtheorem{cor}[definition]{Corollary}
\numberwithin{definition}{section}
\numberwithin{equation}{section}
\DeclareMathOperator{\Cor}{Cor}
\DeclareMathOperator{\Dt}{Dt}
\DeclareMathOperator{\Frac}{Frac}
\DeclareMathOperator{\Image}{Im}
\DeclareMathOperator{\Hom}{Hom}
\DeclareMathOperator{\Ker}{Ker}
\DeclareMathOperator{\Spec}{Spec}
\DeclareMathOperator{\Sw}{Sw}
\DeclareMathOperator{\Res}{Res}
\DeclareMathOperator{\ch}{char}
\DeclareMathOperator{\dt}{dt}
\DeclareMathOperator{\fil}{fil}
\DeclareMathOperator{\gr}{gr}
\DeclareMathOperator{\red}{red}
\DeclareMathOperator{\res}{res}
\DeclareMathOperator{\rsw}{rsw}
\DeclareMathOperator{\sw}{sw}
\newcommand{\lra}{\longrightarrow}
\newcommand{\ol}[1]{\overline{#1}}

\usepackage[hidelinks]{hyperref}
\begin{document}
\title{The characteristic form for Galois cohomology of henselian discrete valuation fields}
\author{Ryosuke Ooe}
\date{}

\maketitle
\begin{abstract}
We extend the characteristic form for characters to the higher Galois cohomology of henselian discrete valuation fields. This construction gives a non-logarithmic analogue of Kato’s refined Swan conductor. We prove the integrality of the Frobenius twist of the characteristic form.
\end{abstract}

\section*{Introduction}

Let $K$ be a henselian discrete valuation field with valuation ring $\calO_K$, maximal ideal $\frakm_K$, and residue field $k$ of characteristic $p>0$.  In \cite{Ka89}, Kato defined the logarithmic ramification filtration of the Galois cohomology group $H^q(K)=H^q(K,\Q/\Z(q-1))$ for $q\ge 1$. We recall the definition of this group in Section 1.1. 

Kato also defined the refined Swan conductor for $H^q(K)$, which is an injection from each graded piece of the logarithmic ramification filtration to a twist of the $q$-th exterior power of the module of differentials with logarithmic poles. 
Write $\fil_n H^q(K)$ for the $n$-th step of Kato’s logarithmic ramification filtration. The subgroup $\fil_0 H^q(K)$ consists
precisely of the tamely ramified classes. For each $n\ge 1$, the refined Swan conductor gives an injection
\[
\rsw_n\colon \fil_n H^q(K)/\fil_{n-1} H^q(K)\lra (\frakm^{-n}_K/\frakm^{-n+1}_K)\otimes_k\Omega^q_k(\log). 
\]
For $n\ge 1$, we define the non-logarithmic ramification filtration by
\[
\fil'_n H^q(K)=\{\chi\in\fil_n H^q(K)\mid \res(\rsw_n(\chi))=0\}.
\]
Here $\Omega_k^q(\log)$ denotes the $q$-th exterior power of $\Omega_k^1(\log)$, the module of differentials with logarithmic poles defined in Section 1.3.
This filtration satisfies
$\fil_{n-1} H^q(K)\subset \fil'_n H^q(K)\subset \fil_n H^q(K)$. 
The subgroup $\fil'_1 H^q(K)$ consists
precisely of the tamely ramified classes.
In equal characteristic, this modification was given earlier by Matsuda \cite{Ma97} for $q=1$ and extended by Krishna--Majumder \cite{KM26-2} to all $q\geq 1$. 
In mixed characteristic, Bright--Newton \cite{BN23} introduced it for $q=2$.

In this paper, we construct an analogous injection for the graded pieces of the non-logarithmic ramification filtration. We call it the characteristic form. The first two properties in the following theorem uniquely characterize the characteristic form.

\begin{thm}\label{thm:main1}
Let $q\ge 1$ and $p>2$. There is a unique family of injections
\[\ch_n\colon\gr'_n H^q(K)
 \lra
 \frakm_K^{-n}/\frakm_K^{-n+1}\otimes_k
 \bigwedge^q H_1(L_{k^{1/p}/\calO_K})
\]
indexed by henselian discrete valuation fields $K$ of residue
characteristic $p$ and integers $n\ge 2$ that satisfies the following
two conditions.
    \begin{enumerate}
        \item Let $L/K$ be a field extension with finite ramification index $e$. Let $\calO_L$ and $l$ be the valuation ring and the residue field, respectively. Then the following diagram is commutative. 
        \[
    \xymatrix@C=5em{
\gr'_n H^q(K)\ar[r]^-{\ch_n}\ar[d]&\mathfrak{m}_K^{-n}/\mathfrak{m}_K^{-n+1} \otimes_{k} \bigwedge^q H_1(L_{k^{1/p}/\calO_{K}})\ar[d]\\
\gr'_{en} H^q(L)\ar[r]^-{\ch_{en}}& \mathfrak{m}_{L}^{-en}/\mathfrak{m}_{L}^{-en+1} \otimes_{l} \bigwedge^q H_1(L_{{l}^{1/p}/\calO_{L}})
    }
    \]

\item The following diagram is commutative. 
 \[
    \xymatrix@C=5em{
\gr_{n-1} H^q(K)\ar[r]^-{\rsw_{n-1}}\ar[d]&\mathfrak{m}_K^{-n+1}/\mathfrak{m}_K^{-n+2} \otimes_{k} \Omega^q_k(\log)\ar[d]^-{\eqref{eq:residue}}\\
\gr'_{n} H^q(K)\ar[r]^-{\ch_{n}}& \mathfrak{m}_{K}^{-n}/\mathfrak{m}_{K}^{-n+1} \otimes_{k} \bigwedge^q H_1(L_{{k}^{1/p}/\calO_{K}})
    }
    \]

This family of injections also satisfies the following condition.

    \item The following diagram is commutative.
 \[
    \xymatrix@C=5em{
\gr'_n H^q(K)\ar[r]^-{\ch_n}\ar[d]&\mathfrak{m}_{K}^{-n}/\mathfrak{m}_{K}^{-n+1} \otimes_{k} \bigwedge^q H_1(L_{{k}^{1/p}/\calO_{K}})\ar[d]^-{\eqref{eq:IItoI}}\\
\gr_{n} H^q(K)\ar[r]^-{\rsw_n}& \mathfrak{m}_K^{-n}/\mathfrak{m}_K^{-n+1} \otimes_{k}\Omega^q_k(\log)\otimes_k k^{1/p}
    }
    \]
    \end{enumerate}
\end{thm}

The construction of the characteristic form for $H^q(K,\Q/\Z(q-1))$ generalizes the characteristic form for $q=1$ defined by Matsuda \cite{Ma97} and Yatagawa \cite{Ya17} in positive characteristic and by Saito \cite{Sa23} in mixed characteristic. 

The idea of the proof of Theorem \ref{thm:main1} is inspired by Borger's
construction of the generic residual perfection \cite{Bo04}. 
Let $\chi\in H^q(K)$ be a wildly ramified class
and put $n=\sw(\chi)>0$.
We say that $\chi$ is of type I if $\res(\rsw_n(\chi))\ne 0$ and of type II otherwise. For a class $\chi$ of type I, condition (2) determines $\ch_{n+1}(\chi)$ from $\rsw_n(\chi)$. 
Suppose that $\chi$ is of type~II.
When $q=1$, the pullback of $\chi$ to the generic residual
perfection is of type~I.
For $q\geq 2$, however, all positive graded pieces of
Kato's logarithmic filtration vanish after this base change,
since the new residue field is perfect.
This vanishing suggests that, in higher degrees, we should
choose extensions that kill the $q$-forms coming from $k$
while allowing some $(q-1)$-forms to survive.
We use a family of extensions of ramification index one. In each extension, the images of all but $q-1$ elements of a chosen $p$-basis of $k$ become $p$-th powers in the new residue field. Thus the image of $\Omega_k^q$ is zero, and the Swan conductor of the restricted class is at most $n-1$. The residues of the refined Swan conductors of these restrictions at level $n-1$ determine $\ch_n(\chi)$ by (1) and (2).

One motivation for studying non-logarithmic ramification comes from geometry. In degree one, the characteristic form is used to compute the characteristic cycle of \'etale sheaves on smooth varieties \cite{Sa17}. In degree two, Bright--Newton \cite{BN23} and Krishna--Majumder \cite{KM26-2} relate the non-logarithmic ramification filtration on the Brauer group to the evaluation of Brauer classes at integral points. These results have been applied to the study of the Brauer--Manin obstruction.

Our second main result is the integrality of the Frobenius
twist of the characteristic form.
For simplicity, we state it here in the following setting.
Let $K$ be a complete discrete valuation field with residue characteristic $p>2$. Assume that the residue field $k$ of $K$
satisfies $[k:k^p]<\infty$. Let $X$ be a regular flat scheme of finite type over $\calO_K$. Assume that the reduced special fiber $D$ is a simple normal crossing divisor with irreducible components $D_i$. Assume that $U=X_K$ is smooth.

We recall the definition of $H^q(U, \Q/\Z(q-1))$ in Section 1.1. In mixed characteristic, we use the Frobenius--Witt differentials defined by Saito \cite{Sa22} to construct the global characteristic form of $\chi\in H^q(U, \Q/\Z(q-1))$.

 Let $\xi_i$ be the generic point of $D_i$
and let $K_i$ be the local field at $\xi_i$. 
For each $i$, let $m_i$ be the least integer
$m\ge 1$ such that $\chi|_{K_i}\in\fil'_{m} H^q(K_i)$.
Let $R'_\chi=\sum_i m_iD_i$ be the total dimension divisor of $\chi$ and $Z_{\chi}$ be the support of $R'_{\chi}-D$. 
 \begin{thm}\label{thm:main2}
  There exists a unique global section
    \[
    \ch'(\chi)\in \Gamma(Z_{\chi}, F\Omega^q_X(pR'_{\chi})|_{Z_{\chi}})
    \]
    whose germ at $\xi_i$ is equal to the Frobenius twist of the characteristic form $\ch(\chi|_{K_i})$
for any $i$ with $D_i\subset Z_{\chi}$.
\end{thm}

We also give an upper bound for the total dimension along the exceptional divisor of the blow-up at a closed point. At a point lying on only one boundary component, we show that the total dimension does not increase when we restrict the class to a one-dimensional regular closed subscheme meeting that component transversely. In positive characteristic, Krishna and Majumder
\cite[Remark 9.10]{KM26-1} raised the question of constructing
a non-logarithmic analogue of their generalized refined Swan conductor. Our construction of the global characteristic form
may be regarded as a partial answer to this question.

This paper consists of four sections. In Section 1, we recall Kato's ramification theory for Galois cohomology. We give some symbol computations  used in Section 2. In Section 2, we define the characteristic form and prove that it defines an injective homomorphism of abelian groups. In Section 3, we prove the functoriality of the characteristic form and complete the proof of Theorem \ref{thm:main1}. In Section 4, we prove the integrality of the Frobenius twist of the characteristic form and define the global characteristic form (Theorem \ref{thm:main2}). We study its behavior under pullback.

\vspace{\baselineskip}

\noindent\textbf{Acknowledgements}

The author would like to express his sincere gratitude to his supervisor Takeshi Saito for reading the manuscript carefully and giving a lot of valuable advice. The author would  like to thank Alexander Lai De Oliveira for drawing his attention to Borger’s work \cite{Bo04}, Yuri Yatagawa for answering his questions about strong cleanliness, and Ahmed Abbes for helpful discussions and comments. This work was supported by JSPS KAKENHI Grant Number JP24KJ0833.

\vspace{\baselineskip}

\noindent \textbf{AI Disclosure}

During the preparation of this paper, the author used
ChatGPT to improve the exposition, examine mathematical
arguments, and explore possible counterexamples.
In particular, ChatGPT suggested the generalization from
$k[T]$ to $k(T)$ in Lemma \ref{lem:kato} and the
counterexample in Remark \ref{rmk:excep}.
It also suggested a simplification of the author's original
proof of Proposition \ref{prop:charform}.
All mathematical statements and proofs appearing in this
paper have been independently checked by the author,
who takes full responsibility for the contents of the paper.

\tableofcontents
\section{Logarithmic theory}

\subsection{Symbols}
Let $X$ be a scheme and $n\in \Z_{>0}$, $r\in \Z$. If $n$ is invertible on $X$, we define the \'etale sheaf $\Z/n(r)$ to be $\mu_n^{\otimes r}$. 
For a smooth scheme over a field of characteristic $p>0$, we define an object $\Z/n(r)$ of $D^b(X_{\acute{e}t})$ by 
\[
\Z/n(r)=\Z/m(r)\oplus W_s\Omega^r_{X,\log}[-r]
\]
where $n=p^sm$, $p\nmid m$. 
There exists a distinguished triangle
\begin{equation}\label{eq:tri}
    \Z/n(1)\lra \mathbf{G}_m\xlongrightarrow{\times n} \mathbf{G}_m\lra \Z/n(1)[1].
\end{equation}

When $X$ is a scheme over $\Q$ or $X$ is smooth over a field of characteristic $p>0$, we let
\[
H^q_n(X)=H^q(X_{\acute{e}t}, \Z/n(q-1)),
\]
and
\[
H^q(X)=H^q(X_{\acute{e}t}, \Q/\Z(q-1))=\lim_{\lra n}H^q_n(X). 
\]

If $X=\Spec R$, then we let $H^q_n(R)=H^q_n(X)$ and $H^q(R)=H^q(X)$. Given $a\in R^{\times}$, let $\{a\}$ be the image of $a$ under the map $R^{\times}\to H^1(R, \Z/n(1))$ induced by \eqref{eq:tri}. 
For $a_1,\dots, a_r \in R^{\times}$, let
\[
\{a_1,\dots,a_r\}=\{a_1\}\cup \cdots \cup\{a_r\}\in H^r(R,\Z/n(r)). 
\]
For $\chi\in H^q_n(R)$, let 
\[
\{\chi, a_1,\dots,a_r\}=\chi\cup \{a_1,\dots,a_r\}\in H^{q+r}_n(R).
\]
We have a pairing
\[
H^q(R)\otimes K^M_r(R)\lra H^{q+r}(R)\]
\[\chi\otimes \{a_1,\dots,a_r\}\mapsto \{\chi,a_1,\dots,a_r\}.
\]

The relation between symbols and cohomology classes is given by the following theorem of Bloch and Kato. 

\begin{thm}[{\cite[Theorem 5.12]{BK86}}]
Let $K$ be a henselian discrete valuation field with residue field of characteristic $p>0$. 
   Assume that the characteristic of $K$ is zero. Then, the map 
   \[
   h^q_{p^n,K}\colon K^M_q(K)/p^n K^M_q(K)\lra H^q(K, \Z/p^n \Z(q))
   \]
   defined by 
   \[
   h^q_{p^n,K}(\{a_1,\dots,a_q\})=\{a_1\}\cup\cdots \cup \{a_q\}
   \]
   is an isomorphism. 
\end{thm}

Suppose in addition that $K$ contains the group $\mu_p$ of all $p$-th roots of unity. We fix a primitive $p$-th root $\zeta$. Let $\check\mu_p=\Hom(\mu_p,\Z/p)$ and take $\check\zeta\in \check\mu_p$ such that $\check\zeta(\zeta)=1$. 

Then the map 
\[
\Z/p(q)\otimes \check\mu_p\cong \Z/p(q-1)
\]
induces an isomorphism
\[
H^q(K,\Z/p\Z(q))\otimes \check\mu_p\cong H^q_p(K).
\]
\subsection{Swan conductor}

Let $A$ be a henselian discrete valuation ring with residue field $k$. Let $K$ be its fraction field and $\frakm_K$ be the maximal ideal of $A$. 
Let $\tilde{A}$ be the henselization of the localization of $A[T]$ at the prime ideal $\mathfrak{m}_KA[T]$. Let $\tilde{K}$ be the fraction field of $\tilde{A}$ and $\tilde{k}$ be the residue field.
Fix a uniformizer $\pi$ of $A$.

\begin{definition}
Let $\chi\in H^q(K)$. The Swan conductor of $\chi$ is the smallest non-negative integer $n$ satisfying
\[
\{\chi, 1+\pi^{n+1}T\}=0 \in H^{q+1}(\tilde{K}). 
\]
The Swan conductor of $\chi$
is denoted by $\sw(\chi)$. We define the logarithmic filtration of $H^q(K)$ by 
\[
\fil_n H^q(K)=\{\chi\in H^q(K)\mid \sw(\chi)\le n\}. 
\]
\end{definition}

In the rest of this section, we assume that
$\ch k=p>0$.
If $\ch(K)=0$, put $e=v_K(p)$ and
$e'=ep/(p-1)$. Let $U^iK_q^M(K)$ be the subgroup of $K_q^M(K)$ generated by symbols of the form
\[
\{1+\pi^ix, y_1,\dots, y_{q-1}\}
\]
where $x\in A$ and $y_1,\dots, y_{q-1}\in K^{\times}$. We define 
\[
U^i(K^M_q(K)/p)=\Image(U^iK^M_q(K)\lra K^M_q(K)/p).
\]

\begin{lemma}[{\cite[Lemma 4.1, Lemma 5.1(i)]{BK86}}]\label{lem:sym1}
The following properties hold.
\begin{enumerate}
    \item $\{U^iK^\times, U^jK^\times\}\subset U^{i+j}K_2^M(K)$. 
    \item  Assume that the characteristic of $K$ is zero. Then, we have $U^{m}(K^M_q(K)/p)=0$ for $m>e'$. 
\end{enumerate}
\end{lemma}

\begin{lemma}[{\cite[Lemma 6.2]{Bo04}}]\label{lem:sym2}
    Let $x, y$ be nonzero elements in $\mathfrak{m}_K$. Then, 
    \[
    \{1+x, 1+y\}\equiv \{1+xy,-y\} \mod U^{v_K(xy)+1}K_2^{\mathrm{M}}(K)
    \]
    where $v_K$ is the normalized valuation on $K$. 
\end{lemma}

Let $A[T_1,T_2]^{(h)}$ denote the henselization of
$A[T_1,T_2]_{\mathfrak m_K A[T_1,T_2]}$. 

\begin{lemma}\label{lem:sym3}
    Let $\chi\in H^q(K)$. Let $n$
 be the Swan conductor of $\chi$ and assume $n>2$. 
\begin{enumerate}
    \item We have
    \[
    \{\chi, 1+\pi^{n-1}T_1\}+\{\chi,1+\pi^{n-1}T_2\}=\{\chi, 1+\pi^{n-1}(T_1+T_2)\}
    \]
in $H^{q+1}(A[T_1,T_2]^{(h)}\otimes_{A} K)$.

    \item We have
    \[
    \{\chi, 1+\pi^{n-1}T_1, T_1\}+\{\chi,1+\pi^{n-1}T_2, T_2\}=\{\chi, 1+\pi^{n-1}(T_1+T_2), T_1+T_2\}
    \]
    in $H^{q+2}(A[T_1,T_2]^{(h)}\otimes_{A} K)$.

    \end{enumerate}
\end{lemma}
\begin{proof}
(1) We have \[
\begin{aligned}
\{\chi, 1+\pi^{n-1}T_1\}+\{\chi,1+\pi^{n-1}T_2\}
&=
\{\chi, (1+\pi^{n-1}T_1)(1+\pi^{n-1}T_2)\}\\
&=
\{\chi, 1+\pi^{n-1}(T_1+T_2)+\pi^{2n-2}T_1T_2\}
\\
&=\{\chi, 1+\pi^{n-1}(T_1+T_2)\}+\{\chi,1+\frac{\pi^{2n-2}T_1T_2}{1+\pi^{n-1}(T_1+T_2)}\}
\\
&=\{\chi, 1+\pi^{n-1}(T_1+T_2)\}.
\end{aligned}
\]
The last equality holds because $2n-2>n$ when $n>2$.

(2) Since $\{1+\pi^{n-1}T,-\pi^{n-1}T\}=0$, we have 
\[
\{\chi, 1+\pi^{n-1}T, T\}=-\{\chi, 1+\pi^{n-1}T,-\pi^{n-1}\}. 
\]
Hence, the claim follows from (1).
\end{proof}

\begin{lemma}\label{lem:sym4}
    Assume that the characteristic of $K$ is zero and $K$
contains a primitive $p$-th root of unity.
Let $m$ be an integer such that $2m>e'$.
Let $a\in A$ and $b\in K^\times$.
   
  \begin{enumerate} 
  \item    We have 
   \[
   \{1+\pi^{m}aT_1,b\}+\{1+\pi^{m}aT_2,b\}=\{1+\pi^{m}a(T_1+T_2),b\}
   \]
in $K^M_2(A[T_1,T_2]^{(h)}\otimes_{A} K)/p$. 
   \item We have 
   \[
   \{1+\pi^{m}aT_1,b, T_1\}+\{1+\pi^{m}aT_2,b, T_2\}=\{1+\pi^{m}a(T_1+T_2),b, T_1+T_2\}
   \]
in $K^M_3(A[T_1,T_2]^{(h)}\otimes_{A} K)/p$.
   \end{enumerate}
\end{lemma}

\begin{proof}
(1) We have
    \[
    \begin{aligned}
   \{1+\pi^{m}aT_1,b\}+\{1+\pi^{m}aT_2,b\}
   &=\{(1+\pi^{m}aT_1)(1+\pi^{m}aT_2),b\}\\
   &=
   \{1+\pi^{m}a(T_1+T_2)+\pi^{2m}a^2T_1T_2,b\}\\
   &=\{1+\pi^{m}a(T_1+T_2),b\}
   \end{aligned}
   \]
   in $K^M_2(A[T_1,T_2]^{(h)}\otimes_{A} K)/p$ by Lemma \ref{lem:sym1}
   because $2m>e'$.

   (2) If $a=0$, the equality is trivial. If $a\ne 0$, the equality follows from (1) and $\{1+\pi^{m}aT, -\pi^{m}aT\}=0$. 
\end{proof}

\subsection{Refined Swan conductor}

Let $A$ be a henselian discrete valuation ring with fraction
field $K$ and residue field $k$ of characteristic $p>0$.
There is an exact sequence of sheaves on
$(\Spec k)_{\mathrm{\acute{e}t}}$
\[
0 \longrightarrow W_s\Omega^{q-1}_{\log}
\longrightarrow W_s\Omega^{q-1}
\xrightarrow{F-1}
W_s\Omega^{q-1}/dV^{s-1}\Omega^{q-2}
\longrightarrow 0.
\]
This exact sequence induces a map
\begin{equation}\label{eq:conn}
\delta_s\colon W_s\Omega^{q-1}_k\lra H^q_{p^s}(k).
\end{equation}
For a smooth $k$-algebra $R$, we also write $\delta_1$ for the
quotient map in the presentation
\[
 H_p^q(R)\simeq
 \operatorname{coker}\bigl(
 C^{-1}-1\colon\Omega_R^{q-1}\longrightarrow
 \Omega_R^{q-1}/d\Omega_R^{q-2}\bigr)
\]
of \cite[(1.3.2)]{Ka89}. We put $\Omega_R^j=0$ for $j<0$.
Kato defined the canonical lifting map
\[
\iota^q_n\colon H^q_n(k)\lra H^q_n(K)
\]
as follows. If $n$ is invertible in $k$ or $q=1$, it is defined by the composition
\[
H^q_n(k)\cong H^q_n(A)\lra H^q_n(K). 
\]
If $n=p^s$, we define $\iota^q_n$ by the formula
\[
\iota^q_n(\{\chi, \bar{a}_1,\dots,\bar{a}_{q-1}\})=\{\iota^1_n(\chi),{a}_1,\dots,{a}_{q-1}\}
\]
for $\chi\in H^1_n(k)$ and $a_1,\dots,a_{q-1}\in A^{\times}$. This is a well-defined homomorphism by \cite{Ka89}. 
By abuse of notation, we denote by $\iota^q_n$ the composition $\iota^q_n\circ\delta_s\colon W_s\Omega^{q-1}_k\to H^q_n(K)$.

Fix a uniformizer $\pi$ of $A$. Let
\[
\lambda_\pi \colon
\Omega_k^{q-1} \oplus \Omega_k^{q-2}
\longrightarrow
H^q(K)
\]
be the homomorphism defined by
\[
\lambda_\pi(\alpha,\beta)
=
\iota^q_p(\alpha)+\{\iota^{q-1}_p(\beta),\pi\}.
\]
By \cite[Proposition 6.1]{Ka89}, the image of $\lambda_{\pi}$ coincides with $\fil_0H^q_{p}(K)$. 
We also denote by $\lambda_\pi$ the homomorphism
\[
H_{p^s}^{q}(k)\oplus H_{p^s}^{q-1}(k)
\lra H_{p^s}^{q}(K)
\]
sending $(a,b)$ to
$\iota_{p^s}^{q}(a)+\{\iota_{p^s}^{q-1}(b),\pi\}$.

We define
\[
\lambda_A^{(1)}\colon
\Omega_k^{q-1}\longrightarrow \fil_0 H^q_p(K)
\]
by
\[
\lambda_A^{(1)}(\alpha)
=
\lambda_\pi(\alpha,0).
\]

We define 
\[
\lambda_A^{(2)}\colon
\Omega_k^{q-2}\longrightarrow H^q_p(K)/\Image \lambda^{(1)}_A
\]
by
\[
\lambda^{(2)}_A(\beta)=\lambda_\pi(0,\beta)\mod \Image \lambda^{(1)}_A. 
\]
The maps $\lambda_A^{(1)}$ and $\lambda_A^{(2)}$ are independent of the choice of $\pi$. We sometimes drop A.
The residue map induces an isomorphism
\[
 \fil_0 H_p^{q+1}(K)/
 \Image\lambda_A^{(1)}
 \xrightarrow{\cong} H_p^q(k)
\]
sending $\lambda_A^{(2)}(\beta)$ to $\delta_1(\beta)$.

\begin{thm}[{\cite[Theorem 5.1, Corollary 5.2, Proposition 6.1]{Ka89}}]\label{thm:kato}
    Let $n\ge 1$. Let $\chi\in \fil_nH^q(K)$. 
    There exists a unique pair $(\alpha,\beta)\in \Omega^q_k\oplus \Omega^{q-1}_k$ such that
    \[
    \{\chi, 1+\pi^nT\}=\lambda_{\pi}(T\alpha, T\beta)\in \fil_0 H^{q+1}(\tilde{K}). 
    \]
\end{thm}

Let $\frakm_K$ be the maximal ideal of  $A$.
We define the module of differentials with log poles by 
\[
\Omega^1_A(\log)=(\Omega^1_A\oplus A\otimes_{\Z}K^\times)/\langle(dx,-x\otimes x)\mid x\in A\setminus\{0\}\rangle
\]
and let $\Omega^1_k(\log)=\Omega^1_A(\log)\otimes_A k$. Let $\Omega^q_k(\log)$ be the $q$-th exterior power of $\Omega^1_k(\log)$.  
\begin{definition}\label{def:rsw}
    The refined Swan conductor of $\chi$ is 
    \[
\rsw_n(\chi)=\frac{\alpha+\beta\wedge d\log \pi}{\pi^n}\in \mathfrak{m}_K^{-n}/\frakm_K^{-n+1}\otimes_k \Omega^q_k(\log )
    \]
    where $(\alpha, \beta)$ is as in Theorem \textup{\ref{thm:kato}}. This is independent of the choice of $\pi$. 
\end{definition}

Let $\gr_nH^q(K)=\fil_n H^q(K)/\fil_{n-1} H^q(K)$. The refined Swan conductor defines the injection
\[
\rsw_n\colon \fil_n H^q(K)/\fil_{n-1} H^q(K)\hookrightarrow \mathfrak{m}_K^{-n}/\frakm_K^{-n+1}\otimes_k \Omega^q_k(\log ).
\]

Next, we recall the functoriality of the refined Swan conductor. 

\begin{lemma}[{\cite[Lemma 2.13]{BN23}}]
    Let $L/K$ be a field extension with finite ramification index $e$. Let $B$ and $l$ be the valuation ring and the residue
field of $L$, respectively. Let $\varphi\colon A\to B$ be the inclusion. Fix a uniformizer $\pi'$ of $B$ and let $\varphi(\pi)=a\pi'^{e}$. Then, the following diagram is commutative:
    \[
\xymatrix@C=5.5em@R=4em{
W_s\Omega_{k}^{q}\oplus W_s\Omega_{k}^{q-1}
  \ar[d]\ar[r]^-{(\delta^q_s,\delta_{s}^{q-1})}
&
H^{q+1}_{p^s}(k)\oplus H^{q}_{p^s}(k)\ar[d]
 \ar[r]^-{\lambda_{\pi}}
&
H^{q+1}_{p^s}(K)
\ar[d]_-{\varphi^*}
\\
W_s\Omega_{l}^{q}\oplus W_s\Omega_{l}^{q-1}
  \ar[r]_-{(\delta_{s}^q,\delta_{s}^{q-1})}
&
H^{q+1}_{p^s}(l)\oplus H^{q}_{p^s}(l)
  \ar[r]_-{\lambda_{\pi'}}
&
H^{q+1}_{p^s}(L) 
}
\]
where the left vertical map sends $(\alpha,\beta)$ to $
(\bar\varphi_*\alpha+\bar\varphi_*\beta\wedge d\log(\bar{a}),
      e\bar\varphi_*\beta)
  $
  and the middle vertical map sends $(\alpha,\beta)$ to $
    (\bar\varphi_*\alpha+\{\bar\varphi_*\beta ,\bar{a}\},
      e\bar\varphi_*\beta). 
  $
\end{lemma}

\begin{lemma}[{\cite[Proposition 4.10]{Bo04}}]\label{lem:rswfunc}
    Let $L/K$ be a field extension with finite ramification index $e$.
    Then, the following diagram is commutative:
    \[
    \xymatrix{
\gr_n H^q(K)\ar[r]\ar[d]&\mathfrak{m}_K^{-n}/\mathfrak{m}_K^{-n+1} \otimes_{k} \Omega^q_k(\log)\ar[d]\\
\gr_{en} H^q(L)\ar[r]& \mathfrak{m}_{L}^{-en}/\mathfrak{m}_{L}^{-en+1} \otimes_{l} \Omega^q_l(\log)
    }
    \]
\end{lemma}

The proof of \cite[Proposition 4.10]{Bo04} also applies
in the henselian setting. The assertion follows
from the defining property of the refined Swan conductor
and the compatibility of $\lambda$ with base change.

We endow $\Omega^\bullet_{k[T_1,\dots,T_s]}$ with the grading determined by $\deg T_i=\deg dT_i=1$ and $\deg\omega=0$ for $\omega\in\Omega_k^\bullet$. Let $\alpha_n$ be the homogeneous component of degree $n$ of $\alpha \in \Omega^q_{k[T_1,\dots,T_s]}$.

\begin{lemma}\label{lem:deg}
Let $k$ be a field of characteristic $p>0$.
    Let $\alpha\in \Omega^{q-1}_{k[T_1,T_2]}$ and assume that the image of $\alpha$ in $H^q_p(k(T_1,T_2))$ is zero. Let $N$ be the maximal integer such that $\alpha_N$ is not zero. If $N>0$, then $\alpha_N$ is a closed form.
\end{lemma}

\begin{proof}
Let $F$ be a field of characteristic $p$. Let $r\ge 0$ and $\xi\in \Omega^r_{F(S)}$. Expanding in powers of $S^{-1}$, we write
    \[\xi=\sum_{i}S^i\alpha_i+\sum_{i}S^{i}\beta_{i}\wedge d\log S
    \]
    where $\alpha_i\in \Omega^{r}_{F}$ and $\beta_{i}\in \Omega^{r-1}_{F}$. Define 
    \[
P_{F,S}(\xi)=\alpha_0+\sum_{i>0}S^i(\alpha_i+\beta_i\wedge d\log S). 
    \]
Then $P_{F,S}\colon \Omega^r_{F(S)}\to \Omega^r_{F[S]}$ is $F$-linear and compatible with $d$ and $C^{-1}$. 
 Thus $P_{F,S}$ induces a map
\[
H_p^{r+1}(F(S))\lra H_p^{r+1}(F[S]).
\]
Applying this construction twice, we see that the natural map
\[
H_p^q(k[T_1,T_2])\lra H_p^q(k(T_1,T_2))
\]
is injective.

Put $R=k[T_1,T_2]$ and $B_R^{q-1}=d\Omega_R^{q-2}$.
Since the image of $\alpha$ in $H_p^q(R)$ is zero, there exists
$\zeta\in\Omega_R^{q-1}$ such that
\[
[\alpha]=C^{-1}(\zeta)-[\zeta]
\in \Omega_R^{q-1}/B_R^{q-1},
\]
where $C^{-1}$ is the inverse Cartier operator.

If $\zeta=0$, then $\alpha$ is exact and the assertion follows.
Otherwise, put $m=\deg\zeta$.
If $pm>N$, then comparison of the degree $pm$
components gives $C^{-1}(\zeta_m)=0$. Since $C^{-1}$ is injective, we have $\zeta_m=0$ and this is a contradiction.
Thus $pm\le N$.

Since $C^{-1}(\zeta)$ is represented by a closed form, we have
$d\alpha=-d\zeta$.
As $d$ preserves degree, comparison of the degree $N$ components
yields $d\alpha_N=0$.
\end{proof}

\begin{lemma}[{\cite[Lemma 3.8]{Ka89}}]\label{lem:inj}
    Let $k$ be a field of characteristic $p>0$. 
    The map $ \Omega^{q-1}_k\to H^q_p(k[T])$ sending $\alpha$ to $\delta_1(T\alpha)$ is injective.
\end{lemma}

\begin{proof}
    Suppose that $\delta_1(T\alpha)=0$. By Lemma \ref{lem:deg}, $T\alpha$ is closed. Hence, we have $\alpha=0$.  
\end{proof}

Kato uses the polynomial version of the following lemma
in the proof of Theorem \ref{thm:kato}.
For completeness, we give a proof.

\begin{lemma}[{cf. \cite[Lemma 5.7]{Ka89}}]\label{lem:kato}
Let $k$ be a field of characteristic $p>0$. Let
$\theta \in H_p^q(k(T))$
and assume that $\theta$ has the following properties \textup{(1)} and \textup{(2)}.
Let
$g_1,g_2,h\colon k(T)\to k(T_1,T_2)$
be the $k$-homomorphisms defined by
\[
g_1(T)=T_1,\qquad
g_2(T)=T_2,\qquad
h(T)=T_1+T_2,
\]
and denote by the same letters the induced maps
$H_p^*(k(T))\longrightarrow H_p^*(k(T_1,T_2)).
$

\begin{enumerate}
\item
We have
\[
g_1(\theta)+g_2(\theta)=h(\theta)
\quad\in H_p^q(k(T_1,T_2)).
\]

\item
There exists $\tau\in H^{q+1}_p(k(T))$ such that 
\[
g_1(\tau)+g_2(\tau)=h(\tau)
\quad\in H_p^{q+1}(k(T_1,T_2))
\]
and 
$\tau=\{\theta, T\}\in H^{q+1}_p(k(T))$. 
\end{enumerate}

Then there exists $\alpha\in\Omega_k^{q-1}$ such that $\theta=\delta_1(T\alpha)$. 
\end{lemma}

\begin{proof}
We first prove that we can take a representative $\omega\in \Omega^{q-1}_{k[T]}$ such that $\delta_1(\omega)=\theta$. 
Choose $\xi\in\Omega^{q-1}_{k(T)}$ representing $\theta$
and put $\xi_+=P_{k,T}(\xi)$ where $P$ is defined in Lemma \ref{lem:deg}.
Applying $P_{k(T_1),T_2}$ to
$g_1(\theta)=h(\theta)-g_2(\theta)$, we have
\[
g_1(\theta)
=\delta_1(h(\xi_+)-g_2(\xi_+))
\quad\text{in }H_p^q(k(T_1)[T_2]).
\]
If we put $T_1=T$ and $T_2=0$, we see that $\omega=\xi_+-\xi_+(0)$
represents $\theta$.

For $\omega_1,\omega_2\in\Omega^{q-1}_{k[T]}$,
we write $\omega_1\equiv\omega_2$ if
$\delta_1(\omega_1)=\delta_1(\omega_2)$
in $H_p^q(k[T])$.
    Let
    \[
    \omega=\sum_{i\ge 0}T^i\alpha_i+\sum_{i\ge 1}T^{i-1}\beta_{i}\wedge dT,
    \]
    where $\alpha_i\in \Omega^{q-1}_k$ and $\beta_{i}\in \Omega^{q-2}_k$. We may assume that $\theta\neq 0$. Let $N$ be the largest integer such that $\omega_N\ne0$. 

    Suppose that $N>1$. 
By condition (1) and Lemma \ref{lem:deg}, we have
$d((g_1+g_2-h)(\omega_N))=0$. 
Since\[
d\omega_N=
T^N d\alpha_N+T^{N-1}
(d\beta_{N}+(-1)^{q-1}N\alpha_N)\wedge dT,
\]
we get
\begin{equation}\label{eq:1}
    ((T_1+T_2)^N-T_1^N-T_2^N)d\alpha_N=0
\end{equation}
and
\begin{equation}\label{eq:2}
((T_1+T_2)^{N-1}-T_1^{N-1})(d\beta_{N}+(-1)^{q-1}N\alpha_N)=0.
\end{equation}

By condition (2), $\tau$ is the image of  
$\sum_{i\ge 1}T^{i-1}\alpha_{i}\wedge dT$. By condition (2) and Lemma \ref{lem:deg}, 
we have 
\begin{equation}\label{eq:3}
((T_1+T_2)^{N-1}-T_1^{N-1})(d\alpha_{N})=0. 
\end{equation}

If $p$ does not divide $N$, we have $\alpha_N=\frac{(-1)^q}{N}d\beta_{N}$ by \eqref{eq:2} and we have $\omega_N=d(\frac{(-1)^q}{N}T^N\beta_{N})\equiv 0$. Hence, replacing $\omega$ by $\omega-\omega_N$, we may assume $p\mid N$. 
If $p\mid N$, we have $d\beta_N=0$ from \eqref{eq:2}. 
If $N$ is not a power of $p$, we have $d\alpha_N=0$ from \eqref{eq:1}. If $N$ is a power of $p$, we have $d\alpha_N=0$ from \eqref{eq:3}. There exist $\alpha'_N\in \Omega^{q-1}_k$ and $\beta'_N\in \Omega^{q-2}_k$ such that $C^{-1}(\alpha'_N)=[\alpha_N]$ and $C^{-1}(\beta'_N)=[\beta_N]$. So, we have 
\[
\omega_N\equiv T^{N/p}\alpha'_N+T^{N/p-1}\beta'_N\wedge dT
\]
and we may assume that $N=1$. 

Finally, we have $\beta_1\wedge dT\equiv (-1)^{q-1}T d\beta_1$, so we have $\omega\equiv T(\alpha_1+(-1)^{q-1}d\beta_1)$. 

\end{proof}

\begin{lemma}\label{lem:deltaeq}
Suppose that $\ch K=p>0$. Let $\pi$ be a uniformizer of $K$. 
There exists a homomorphism 
\begin{equation}\label{eq:deltaeq}
\delta_{A}\colon \Omega^q_A\otimes_Ak\lra H_p^{q+1}(\widetilde{K})/\Image (\lambda^{(1)}_{\widetilde{A}})
\end{equation}
sending $\omega$ to $\delta_1(\omega T/\pi)$ where $\delta_1$ is the map \eqref{eq:conn}. 
\end{lemma}

\begin{proof}
For $\eta\in\Omega_A^q$, the class $\delta_1(T\eta)$
is contained in 
$\Image(\lambda_{\widetilde{A}}^{(1)})$.
\end{proof}

\begin{lemma}\label{lem:deltamix}
Suppose that $\ch K=0$ and $e=v_K(p)>1$. Let $\pi$ be a uniformizer of $K$. 
Let $\mu_p$ be the group of all $p$-th roots of unity and let $K_\mu=K(\mu_p)$. Let $A_\mu$ and $k_\mu$ be the valuation ring and
the residue field of $K_\mu$, respectively.
There exists a homomorphism 
\begin{equation}\label{eq:deltamap}
\delta_{A,\mu}\colon \Omega^q_A\otimes_Ak\lra H_p^{q+1}(\widetilde{K_\mu})/\Image (\lambda^{(1)}_{\widetilde{A_\mu}})
\end{equation}
sending $adx_1\wedge\dots \wedge dx_q$ to $\left\{1-\frac{p(\zeta-1)}{\pi} ax_1\dots x_qT, x_1,\dots,x_q \right\}\otimes\check\zeta$ where $a\in A, x_1,\dots,x_q\in A-\{0\}$. 
\end{lemma}

\begin{proof}
Let $r=e(K_\mu/K)$. Let $c=p(\zeta-1)/\pi$. 
We may assume that $a\neq 0$.
For $a,b\in A$, we have 
\begin{align*}
&\left\{1-cax_1\dots x_qT, x_1,\dots,x_q \right\}+\left\{1-c bx_1\dots x_qT, x_1,\dots,x_q \right\}\\
=& \left\{1-c(a+b)x_1\dots x_qT, x_1,\dots,x_q \right\}
\end{align*}
since $2re'-2r>re'$ by the assumption that $e>1$. 

For $y_1\in A-\{0\}$, we have 
\begin{align*}
&\left\{1-c ax_1\cdots x_qT, x_1,\dots,x_q \right\}+\left\{1-c ay_1x_2\cdots x_qT, y_1,x_2,\dots,x_q \right\}\\
=& -\left\{1-c ax_1\cdots x_qT, cax_2\cdots x_qT,x_2,\dots,x_q \right\}\\
&\qquad-\left\{1-c ay_1x_2\cdots x_qT, cax_2\cdots x_qT,x_2,\dots,x_q \right\}\\
=&-\left\{1-c a(x_1+y_1)x_2\cdots x_qT, cax_2\cdots x_qT,x_2,\dots,x_q \right\}\\
=&\left\{1-c a(x_1+y_1)x_2\cdots x_qT, x_1+y_1,x_2,\dots,x_q \right\}. 
\end{align*}
Here, we use the Steinberg relations. The last equality assumes $x_1+y_1\ne 0$.
If $x_1+y_1=0$, the preceding expression is zero.

To verify the Leibniz rule, let $y_1\in A-\{0\}$. We have 
\begin{align*}
&\left\{1-c ax_1y_1x_2\cdots x_qT, x_1,x_2,\dots,x_q \right\}+\left\{1-c ay_1x_1x_2\cdots x_qT, y_1,x_2,\dots,x_q \right\}\\
=& \left\{1-c ax_1y_1x_2\cdots x_qT, x_1y_1,x_2,\dots,x_q \right\}. 
\end{align*}

For $a,b\in A$, we have 
    \begin{align*}
    &\{1-cax_1\cdots x_qT, x_{1},\dots, x_{q}\}-\{1-c(a+\pi b)x_1\cdots x_qT, x_{1},\dots, x_{q}\}\\
    =&-\{1-\frac{c\pi bx_1\cdots x_qT}{1-cax_1\cdots x_qT}, x_{1},\dots, x_{q}\}
    \end{align*}
     and this is contained in $\Image(\lambda^{(1)}_{\widetilde{A_\mu}})$.

Finally, we verify the alternating property. Let $x_1=x_2=x$. If $p\ne 2$, we have 
\[
\{1-cax_1\dots x_qT, x,x,\dots, x_{q}\}=0 
\]
since $\{x,x\}=\{x,-1\}$ is annihilated by 2. If $p=2$, we have 
\[
\{1-cax_1\dots x_qT, x,x,\dots, x_{q}\}\in U^{e'+e-1}K^M_{q+1}(\widetilde K_\mu)/2=0
\]
since $re'+re-1>re'$. 
\end{proof}
\section{Non-logarithmic theory}
Let $q\ge 1$. Let $K$ be a henselian discrete valuation field with residue field $k$ of positive characteristic $p$. We assume that $[k:k^p]\ge p^{q-1}$. 
In this section, we define the characteristic form for $H^q(K)$. 

\subsection{Non-logarithmic ramification filtration}
\begin{definition}
    We define the non-logarithmic ramification filtration of $H^q(K)$ by
    \[
\fil'_n H^q(K)=\{\chi\in \fil_{n}H^q(K)\mid \res(\rsw_n(\chi))=0\}
    \]
    for $n\ge 1$. 
    For $\chi\in H^q(K)$, the smallest integer $n$ satisfying $\chi\in \fil'_n H^q(K)$ is called the total dimension of $\chi$ and is denoted by  $\dt(\chi)$. For $n\ge 2$, we put
\[
\gr'_nH^q(K)
=\fil'_nH^q(K)/\fil'_{n-1}H^q(K).
\]
\end{definition}

\begin{definition}
Let $\chi\in H^q(K)$. 
    Let $n=\sw(\chi)>0$ and 
    \[
    \rsw_n(\chi)=\frac{\alpha+\beta\wedge d\log \pi}{\pi^n}
    \] 
    where $\alpha\in \Omega^q_k, \beta\in \Omega^{q-1}_k$. 
    We say that $\chi$ is of type I if $\beta\ne0$ and  of type II if $\beta=0$. 
\end{definition}

By definition, $\chi$ is of type I (resp. type II) if and only if we have $\dt(\chi)=\sw(\chi)+1$ (resp. $\dt(\chi)=\sw(\chi))$. 

\begin{lemma}\label{lem:tame}
    Let $L/K$ be a tamely ramified extension with  ramification index $e$. Let $\chi\in H^q(K)$.
    If the Swan conductor of $\chi$ is $n$, the 
    Swan conductor of $\chi|_L\in H^q(L)$ is en. 
   If $\chi$ is of type I (resp. type II), then $\chi|_L\in H^q(L)$ is of type I (resp. type II). 
\end{lemma}

\begin{proof}
The case $n=0$ follows from the preservation of $\fil_0$. Assume $n>0$. 
Let $\pi'$ be a uniformizer of $L$ and let $\pi=a\pi'^{e}$. Let $n=\sw(\chi)$ and 
    \[
    \rsw_n(\chi)=\frac{\alpha+\beta\wedge d\log \pi}{\pi^n}
    \] 
    where $\alpha\in \Omega^q_k, \beta\in \Omega^{q-1}_k$.  
By Lemma \ref{lem:rswfunc}, we have 
  \[
    \rsw_{en}(\chi|_L)=\frac{\alpha_l+\beta_l\wedge (d\log \bar{a} +ed\log \pi')}{\pi^{n}}
    \] 
    where $\alpha_l\in \Omega^q_l$ and $\beta_l\in \Omega^{q-1}_l$ are the images of $\alpha$ and $\beta$, respectively. 
    Since $L/K$ is tamely ramified, $e$ is not divisible by $p$ and the maps on differential forms are
injective. Hence, if $\beta\ne 0$, then $\res(\rsw_{en}(\chi|_L))\ne 0$. If $\beta=0$ and $\alpha\ne 0$, then $\alpha_l\ne0$. 
\end{proof}

\begin{lemma}\label{lem:IIp|n}
  Let $\chi\in H^q(K)$ with $\sw(\chi)>0$. If $\chi$ is of type \textup{II}, then the Swan conductor of $\chi$ is divisible by $p$. 
\end{lemma}
\begin{proof}
    Let $n=\sw(\chi)$ and 
    \[
    \rsw_n(\chi)=\frac{\alpha+\beta\wedge d\log \pi}{\pi^n} 
    \]
    where $\alpha\in \Omega^q_k,\beta\in \Omega^{q-1}_k$. 
    By \cite[Lemma 2.17]{BN23}, we have $d\beta=(-1)^qn\alpha$. Since $\chi$ is of type II, we have $\beta= 0$ and $\alpha\ne 0$. Hence $n$ is divisible by $p$. 
\end{proof}
\begin{lemma}\label{lem:excep}
    Assume that $\ch K=0$ and $v_K(p)=1$. Suppose that $\chi\in H^q(K)$ is of type II. Let $n=\sw(\chi)>0$. Then, we have $(p,n)=(2,2)$. 
\end{lemma}

\begin{proof}
By Lemma \ref{lem:IIp|n}, $p$ divides $n$, so $n\ge2$.
    Suppose $n>2$. Since $v_K(p)=1$, we have $n>e'=p/(p-1)$. By \cite[Lemma 2.19 (2)]{BN23}, we have $\sw(p\chi)=n-1$ and $p\chi$ is of type II. By Lemma \ref{lem:IIp|n}, both $n$ and $n-1$ are divisible by $p$ and this is a contradiction.

    Hence we have $n=2$. By Lemma \ref{lem:IIp|n}, $n$ is divisible by $p$, so $p=2$. 
\end{proof}

\subsection{Cotangent complex}

First, we recall the basic properties of the cotangent complex. See \cite{Il71}, \cite[Section 14.1]{Sa26} for details.  

\begin{definition}
Let $A$ be a local ring with residue field $k$ of positive characteristic $p>0$.  
    We call a family $(x_i)_{i\in \Lambda}$ of elements of $A$ a \emph{lifted $p$-basis}
if its image $(\overline{x}_i)_{i\in \Lambda}$ in $k$ is a $p$-basis of $k$.
\end{definition}

\begin{lemma}[{\cite[Lemma 14.1.5]{Sa26}}]\label{lem:wa}
    Let $A$ be a discrete valuation ring with residue field $k$
of characteristic $p>0$. Let $a\in A$ and put $k'=k(\bar a^{1/p})$. The surjection
$A[X]\to k'$ sending $X$ to $\bar a^{1/p}$ induces a map
\[
 H_1(L_{k'/A})\longrightarrow H_1(L_{k'/A[X]})=N_{k'/A[X]}.
\]
There is a unique element $w(a)\in H_1(L_{k'/A})$ whose image is
the class of $a-X^p$.
\end{lemma}

Note that our sign convention for $w(a)$ is opposite to that
of \cite[Lemma 14.1.5]{Sa26}.

\begin{lemma}
    Let $A$ be a discrete valuation ring with residue field $k$ such that $\Fp\subset A$. Then the negative of the boundary map
\begin{equation}\label{eq:partial}
-\partial_A\colon H_1(L_{k^{1/p}/A})
\lra \Omega^1_{A/\Fp}\otimes_A k^{1/p}
\end{equation}
is an isomorphism sending $w(a)$ to $da$ for every $a\in A$.
\end{lemma}

\begin{proof}
    The morphisms $\Fp\to A\to k^{1/p}$ induce a distinguished triangle
    \[
    L_{A/\Fp}\otimes_A^{\mathbf{L}} k^{1/p}\lra L_{k^{1/p}/\Fp}\lra L_{k^{1/p}/A}\lra.
    \]
    Since $H_1(L_{k^{1/p}/\Fp})=0$, the sequence 
    \[
    0\lra H_1(L_{k^{1/p}/A})\lra \Omega^1_A\otimes_A k^{1/p}\lra \Omega^1_{k^{1/p}}
    \]
    is exact. 
    The right map is zero, so the middle map is an isomorphism. 
By Lemma \ref{lem:wa} and our sign convention, we have
\[
-\partial_A(w(a))=da
\]
since $d(a-X^p)=da$ in $\Omega^1_{A[X]/\Fp}$.

\end{proof}

\begin{prop}[{\cite[Proposition 14.1.3]{Sa26}}]\label{prop:h1}
Let $A$ be a discrete valuation ring with fraction field $K$ and residue field $k$ of characteristic $p>0$.  
Let $k^{1/p}=\{a\in \bar{k}\mid a^p\in k\}$.
    There is an exact sequence
    \begin{equation}\label{eq:exseqH1}
0\lra \mathfrak{m}_K/\mathfrak{m}_K^2\otimes_k k^{1/p}\xlongrightarrow{w} H_1(L_{k^{1/p}/A})\xrightarrow{-\partial} \Omega^1_k\otimes_k k^{1/p}\lra 0. 
    \end{equation}
    Here $\partial$ is the composite of the natural map
\[
H_1(L_{k^{1/p}/A}) \longrightarrow H_1(L_{k^{1/p}/k})
\]
and the boundary map associated with
$\Fp \to k \to k^{1/p}$.
The map $-\partial$ sends $w(a)$ to $d\bar{a}$ for every $a \in A$.
\end{prop}

\begin{definition}
    Let $\mathbf{x}=(x_i)_{i\in \Lambda}$ be a lifted $p$-basis. We denote by $s_{\mathbf{x}}$ the section
    \[
    s_{\mathbf{x}}\colon
\Omega_k^1\otimes_k k^{1/p}
\longrightarrow
H_1(L_{k^{1/p}/A})
\]
defined by $s_{\mathbf{x}}(d\ol{x_i})=wx_i$. 
\end{definition}

For the rest of this section, let $A$ be a henselian discrete valuation ring with fraction field $K$ and residue field $k$ of positive characteristic $p>0$. 
We also denote by $s_{\mathbf{x}}$ the induced maps
on exterior powers.
For $\alpha\in\Omega_k^{q-1}\otimes_k k^{1/p}$,
we write
\[
\alpha\wedge w\pi
:=s_{\mathbf{x}}(\alpha)\wedge w\pi
\in\bigwedge^q H_1(L_{k^{1/p}/A}).
\]
This is independent of the choice of $\mathbf{x}$
since $\Ker(-\partial)=k^{1/p}w\pi$ by \eqref{eq:exseqH1}.

\begin{definition}
    Fix a lifted $p$-basis $\mathbf{x}=(x_i)_{i\in \Lambda}$ in $A$. Let $J=\{j_1,\dots,j_{q-1}\}$ be a subset of $\Lambda$. 
 Let $i\in \Lambda\backslash J$. 
 We define an extension $A_{\mathbf{x},i,J}$ to be the completion of the localization of 
 \[
 A[X_{i},u_{i}, X_{m}\mid m\notin J\cup\{i\}]/(x_{i}-X_{i}^p-u_{i}^p\pi, X_{m}^p-x_{m}\mid m\notin J\cup \{i\})
 \]
 at $(\pi)$. 
 Let $K_{\mathbf{x},i,J}$ be the fraction field of $A_{\mathbf{x},i,J}$ and $k_{\mathbf{x},i,J}$ be the residue field. 
\end{definition}

\begin{lemma}
Let $\mu_p$ be the group of all $p$-th roots of unity and let $K_\mu=K(\mu_p)$. 
\begin{enumerate}
    \item We have $K_\mu\cap K_{\mathbf{x},i,J}=K$.
    \item Put
$K_\mu'=K_{\mathbf{x},i,J}K_\mu$. Then we have 
$[K_\mu':K_{\mathbf{x},i,J}]=
[K_\mu:K]$.
\end{enumerate}

\end{lemma}
\begin{proof}
    By the definition of $A_{\mathbf{x},i,J}$, we have
\[
k':=k_{\mathbf{x},i,J}=
k(u_i)
(\overline{x_i}^{1/p},
\overline{x_m}^{1/p}
\mid
m\notin J\cup\{i\}).
\]
Thus $k'/k(u_i)$ is purely inseparable. Since $k$ is algebraically closed in $k(u_i)$, every element of $k'$ which is algebraic over $k$ is purely inseparable over $k$.

Put $E=K_\mu\cap K_{\mathbf{x},i,J}$. Since $K_{\mathbf{x},i,J}/K$ has ramification index one, we have $e(E/K)=1$. Moreover, the residue field of $E$ is contained in both $k_\mu$ and $k'$. Since $k_\mu/k$ is separable and every subextension of $k'/k$ which is algebraic over $k$ is purely inseparable, the residue field of $E$ is $k$. Since $E/K$ is an intermediate extension of the tame extension $K_\mu/K$, we have $[E:K]=e(E/K)f(E/K)=1$. (2) follows from (1). 
\end{proof}

\begin{lemma}\label{lem:glue}
    Suppose $[k:k^p]\ge p^q$. Fix a lifted $p$-basis  $\mathbf{x}=(x_i)_{i\in \Lambda}$ in $A$. 
The map
\begin{equation}\label{eq:glue}
\bigwedge^q H_1(L_{{k^{1/p}}/A})\lra\prod_{i\in \Lambda}\prod_{{\substack{J\subseteq\Lambda\setminus\{i\}\\ \#J=q-1}}}\bigwedge^qH_1(L_{{k_{\mathbf{x}, i,J}^{1/p}}/A_{\mathbf{x},i,J}})
\end{equation}
of abelian groups is injective.  
\end{lemma}

\begin{proof}
The map
    \begin{equation}\label{eq:phiiJ}
\varphi_{i,J}\colon H_1(L_{k^{1/p}/A})\lra H_1(L_{k_{\mathbf{x},i,J}^{1/p}/A_{\mathbf{x},i,J}})
\end{equation}
induced by the inclusion $A\to A_{\mathbf{x},i,J}$ sends $wx_{i}$ to $u_i^pw\pi$ and $wx_m$ to 0 for  $m\notin J\cup\{i\}$. 
The image of $w\pi\wedge wx_{j_1}\wedge \dots\wedge wx_{j_{q-1}}$ under $\varphi_{i, \{j_1,\dots,j_{q-1}\}}$ is not zero for any $i\notin \{j_1,\dots,j_{q-1}\}$. 
The image of $wx_{j_1}\wedge \dots \wedge wx_{j_q}$ under $\varphi_{j_1, \{j_2,\dots,j_q\}}$ is not zero. Since $u_i$ is transcendental over $k^{1/p}$, the injectivity follows.
\end{proof}

\subsection{Classes of type II}

In this subsection, we prepare for the definition of the
characteristic form for classes of type II.

\begin{definition}\label{def:delta}
    Fix a lifted $p$-basis $\mathbf{x}=(x_i)_{i\in \Lambda}$ in $A$. Let $\alpha\in \Omega^q_k$ and let 
    \[
\alpha=\sum_{I}a_Id\ol{x_{i_1}}\wedge\dots\wedge d\ol{x_{i_q}}
    \]
    where $a_I\in k$. For each $I$ with $a_I\ne 0$, fix a lift
$\widetilde a_I\in A$ of $a_I$. Let
\[
\widetilde{\alpha}=\sum_{I}\widetilde{a_I}dx_{i_1}\wedge\dots\wedge dx_{i_q} \in \Omega^q_A.
\]
\begin{enumerate}
    \item Suppose $\ch K=p>0$. We define $\delta_{\alpha,\mathbf{x}}(T)$ to be the image of $\delta_1(T\widetilde{\alpha}/\pi)$ in $\ H^{q+1}_p(\widetilde{K})/\Image \lambda^{(1)}_{\widetilde{A}}$
 as in Lemma \textup{\ref{lem:deltaeq}}.

\item Suppose $\ch K=0$ and $v_K(p)>1$. Let
\[
\delta_{\alpha,\mathbf{x},\mu}(T)
=\delta_{A,\mu}(\widetilde{\alpha})\in H^{q+1}_p(\widetilde{K_\mu})/\Image \lambda_{\widetilde{A_\mu}}^{(1)}
\]
where $\delta_{A,\mu}$ is the map \eqref{eq:deltamap} in Lemma \textup{\ref{lem:deltamix}}. 
We define
\[
\delta_{\alpha,\mathbf{x}}(T)
=
[K_\mu:K]^{-1}
\Cor_{\widetilde{K_\mu}/\widetilde{K}}
(\delta_{\alpha,\mathbf{x},\mu})
\in H^{q+1}_p(\widetilde{K})/\Image \lambda^{(1)}_{\widetilde{A}}. 
\]

\item Let $\psi\in H^{q+1}(\widetilde{K})$. We define $\psi_{\alpha,\mathbf{x}}(T)=\psi-\delta_{\alpha,\mathbf{x}}(T)\in H^{q+1}(\widetilde{K})/\Image \lambda^{(1)}_{\widetilde{A}}$. 

\end{enumerate}

\end{definition}

We often abbreviate $\delta_{\alpha,\mathbf{x}}(T), \psi_{\alpha,\mathbf{x}}(T)$ by $\delta_{\alpha,\mathbf{x}}, \psi_{\alpha,\mathbf{x}}$. 

\begin{remark}
    The class $\delta_{\alpha,\mathbf{x}}$ is independent of the choices of lifts $\widetilde{a_I}$. 
\end{remark}

\begin{lemma}\label{lem:beta}
Let $\chi\in H^q(K)$ and $n=\sw(\chi)$. Suppose $(p,n)\ne (2,2)$. Suppose that $\chi$ is of type II and let
\[
\rsw_n(\chi)=\frac{\alpha}{\pi^n}
\]
where $\alpha\in \Omega^q_k$. 
Let $\psi=\{\chi, 1+\pi^{n-1}T\}$.
   There exists a unique
$\beta_{\psi,\mathbf{x}}\in\Omega_k^{q-1}$
such that
\begin{equation}\label{eq:psi}
\lambda^{(2)}_{\widetilde A}
(T\beta_{\psi,\mathbf{x}})
=
\psi_{\alpha,\mathbf{x}} \in  H^{q+1}(\widetilde{K})/\Image(\lambda^{(1)}_{\widetilde{A}}). 
\end{equation}
\end{lemma}

    \begin{proof}
Let $A[T,S]^{(h)}$ denote the henselization of
$A[T,S]_{\frakm_K A[T,S]}$. 

    Suppose $\ch K=p>0$. By Definition \ref{def:delta} (1), we have
        \[
\begin{aligned}
    \{\delta_{\alpha,\mathbf{x}},1+\pi S\}
&=\sum_I\{TS\tilde{a_I}x_{i_1}\cdots x_{i_q},x_{i_1},\dots, x_{i_q},-\pi S\}
-\sum_I\{TS\tilde{a_I}x_{i_1}\cdots x_{i_q},x_{i_1},\dots, x_{i_q},1+\pi S\}\\
&=
\{\lambda_{\pi}(\alpha TS,0),-\pi S\}
\end{aligned}
\]
since we have 
\[
\frac{1}{\pi}d\log (1+\pi S)=Sd\log(-\pi S)-Sd\log(1+\pi S)
\]
and $\lambda_{\pi}(\alpha TS,0)\in \fil_0 H^{q+1}(A[T,S]^{(h)}\otimes_A K)$. 

Next, suppose $\ch K=0$. By Lemma \ref{lem:sym2}, we have
\[
\{\delta_{\alpha,\mathbf{x},\mu},1+\pi S\}
=
\Res
\{\lambda_{\pi}(\alpha TS,0),-\pi S\}
\]
where $\Res$ is the restriction map.
By the projection formula and
$\Cor
\circ
\Res=[K_\mu:K]$,
we obtain
\[
\{\delta_{\alpha,\mathbf{x}},1+\pi S\}
=
\{\lambda_{\pi}(\alpha TS,0),-\pi S\}.
\]

On the other hand, by Lemma \ref{lem:sym2}, we have
\[
\{1+\pi^{n-1}T,1+\pi S\}
\equiv
\{1+\pi^nTS,-\pi S\}
\pmod{U^{n+1}K_2^M(A[T,S]^{(h)}\otimes_A K)}.
\]
Since \(\chi\in\fil_n H^q(K)\), the pairing of
\(\chi\) with \(U^{n+1}K_2^M\) is zero. Therefore
\[
\begin{aligned}
\{\psi,1+\pi S\}
&=
\{\chi,1+\pi^{n-1}T,1+\pi S\}\\
&=
\{\chi,1+\pi^nTS,-\pi S\}.
\end{aligned}
\]
The defining property of the refined Swan conductor yields
\[
\{\chi,1+\pi^nTS\}
=
\lambda_{\pi}(\alpha TS,0).
\]

Hence we have 
$\{\psi_{\alpha,\mathbf{x}},1+\pi S\}=0$
and $\psi_{\alpha,\mathbf{x}}\in \fil_0H^{q+1}(\widetilde{K})/\Image \lambda_{\widetilde{A}}^{(1)}$. 
Since $p\mid n$ and $(p,n)\ne(2,2)$, we have $n>2$.
In mixed characteristic, Lemma \ref{lem:excep} gives $v_K(p)>1$.
Hence, in either case, we have
\[
(1+\pi^{n-1}T)^p\equiv 1\pmod{\pi^{n+1}}.
\]
Thus $\psi_{\alpha,\mathbf{x}}$ is represented by a class in
$\fil_0 H_p^{q+1}(\widetilde{K})$.

We verify that its residue in $H_p^q(k(T))$ satisfies
the two conditions of Lemma \ref{lem:kato}.
For $\psi$, they follow from
Lemma \ref{lem:sym3}.
For $\delta_{\alpha,\mathbf{x}}$, they follow directly from
$Td\log T=dT$ in equal characteristic and from
Lemma \ref{lem:sym4} in mixed characteristic.

By Lemma \ref{lem:inj} and Lemma \ref{lem:kato},
there exists a unique form
$\beta_{\psi,\mathbf{x}}\in\Omega_k^{q-1}$
such that
\begin{equation}\label{eq:delta}
\lambda^{(2)}_{\widetilde{A}}
(T\beta_{\psi,\mathbf{x}})
=
\psi_{\alpha,\mathbf{x}}.
\end{equation}

\end{proof}

\begin{lemma}\label{lem:alpha}
Let $\chi\in H^q(K)$ be of type II and let
$n=\sw(\chi)$. Suppose that $(p,n)\ne(2,2)$.
Write
\[
\rsw_n(\chi)=\frac{\alpha}{\pi^n}
\]
where $\alpha\in\Omega_k^q$.
Fix a lifted $p$-basis $\mathbf{x}=(x_i)_{i\in\Lambda}$
in $A$.
Then for each pair $(i,J)$, there exists a unique $\alpha_{\mathbf{x},i,J}\in\Omega_{k_{\mathbf{x},i,J}}^{q-1}$
such that
\[
\varphi_{i,J}(s_{\mathbf{x}}(\alpha))
=\alpha_{\mathbf{x},i,J}\wedge w\pi
\]
where $\varphi_{i,J}$ is induced by the map \eqref{eq:phiiJ}. We have 
\[
\delta_{\alpha,\mathbf{x}}(T)|_{\widetilde{K_{\mathbf{x},i,J}}}
=\lambda_{\widetilde{A_{\mathbf{x},i,J}}}^{(2)}(T\alpha_{\mathbf{x},i,J}).
\]
\end{lemma}

\begin{proof}
  For brevity, we write $K', A', k'$ for $K_{\mathbf{x},i, J}, A_{\mathbf{x},i,J}, k_{\mathbf{x},i, J}$. 
  Let $J=\{j_1,\ldots,j_{q-1}\}$ with
$j_1<\cdots<j_{q-1}$.
Let $a_{i,J}$ be the coefficient of
$d\bar x_i\wedge d\bar x_{j_1}\wedge\cdots
\wedge d\bar x_{j_{q-1}}$ in $\alpha$,
with the sign determined by this ordering.
Put
\[
\alpha_{\mathbf{x},i,J}
=(-1)^{q-1}u_i^p a_{i,J}
d\bar x_{j_1}\wedge\cdots\wedge d\bar x_{j_{q-1}}
\in\Omega_{k'}^{q-1}.
\]
Since $\varphi_{i,J}$ sends $wx_i$ to $u_i^pw\pi$
and $wx_m$ to zero for $m\notin J\cup\{i\}$,
we have
\[
\varphi_{i,J}(s_{\mathbf{x}}(\alpha))
=\alpha_{\mathbf{x},i,J}\wedge w\pi.
\]
 Suppose $\ch K=p>0$. 
Using
$x_i=X_i^p+u_i^p\pi
=
X_i^p(1+u_i^p\pi/X_i^p)$,
we obtain
\[
\begin{aligned}
\delta_{\alpha,\mathbf{x}}|_{\widetilde K'}
&=\delta_1\left(
  \frac{T}{\pi}\tilde{a}_{i,J}u_i^p
  \,d\pi\wedge dx_{j_1}\wedge\cdots\wedge dx_{j_{q-1}}
  \right)\\
&=\delta_1\left(
  (-1)^{q-1}T\tilde {a}_{i,J}u_i^p
  \,dx_{j_1}\wedge \cdots \wedge dx_{j_{q-1}}\wedge d\log\pi
  \right)\\
  &=\lambda_{\pi}(0,T\alpha_{\mathbf{x},i,J}).
\end{aligned}
\]
Suppose $\ch K=0$. Put
$b_{i,J}=\widetilde a_{i,J}x_ix_{j_1}\cdots x_{j_{q-1}}$.
Using
$x_i=X_i^p+u_i^p\pi
=
X_i^p(1+u_i^p\pi/X_i^p)$,
we obtain
\[
\begin{aligned}
\delta_{\alpha,\mathbf{x},\mu}|_{\widetilde{K_\mu'}}
&=
\left\{
1-\frac{p(\zeta-1)}{\pi}b_{i,J}T,
X_i^p
\left(
1+\frac{u_i^p\pi}{X_i^p}
\right),
x_{j_1},\ldots,x_{j_{q-1}}
\right\}
\otimes\check\zeta
\\
&=
\left\{
1-\frac{p(\zeta-1)}{\pi}b_{i,J}T,
1+\frac{u_i^p\pi}{X_i^p},
x_{j_1},\ldots,x_{j_{q-1}}
\right\}
\otimes\check\zeta
\\
&=
\left\{
1-\frac{p(\zeta-1)u_i^p}{X_i^p}b_{i,J}T,
-\frac{u_i^p\pi}{X_i^p},
x_{j_1},\ldots,x_{j_{q-1}}
\right\}
\otimes\check\zeta
\\
&=
\left\{
1-\frac{p(\zeta-1)u_i^p}{X_i^p}b_{i,J}T,
-\pi,
x_{j_1},\ldots,x_{j_{q-1}}
\right\}
\otimes\check\zeta.
\end{aligned}
\]
It follows that
\[
\delta_{\alpha,\mathbf{x},\mu}|_{\widetilde{K_\mu'}}
=
\Res_{\widetilde{K_\mu'}/\widetilde{K'}}
\lambda_{\pi}(0,T\alpha_{{\mathbf{x},i,J}}).
\]
Let $d=[K_\mu:K]$. 
By the compatibility of restriction and corestriction with base change, we have
\[
\begin{aligned}
\delta_{\alpha,\mathbf{x}}|_{\widetilde{K'}}
&=
d^{-1}
\Res_{\widetilde{K'}/\widetilde{K}}
\Cor_{\widetilde{K_\mu}/\widetilde{K}}
(\delta_{\alpha,\mathbf{x},\mu})\\
&=
d^{-1}
\Cor_{\widetilde{K_\mu'}/\widetilde{K'}}
\Res_{\widetilde{K_\mu'}/\widetilde{K_\mu}}
(\delta_{\alpha,\mathbf{x},\mu})\\
&=
d^{-1}
\Cor_{\widetilde{K_\mu'}/\widetilde{K'}}
\Res_{\widetilde{K_\mu'}/\widetilde{K'}}
\lambda_{\pi}(0,T\alpha_{\mathbf{x},i,J})\\
&=
\lambda_{\pi}(0,T\alpha_{\mathbf{x},i,J}).
\end{aligned}
\]
\end{proof}

\begin{prop}\label{prop:mix}
  Suppose that $\chi\in H^q(K)$ is of type II. Let $n$ be the Swan conductor of $\chi$. Suppose that $(p,n)\ne (2,2)$. 
Fix a lifted $p$-basis $\mathbf{x}=(x_i)_{i\in \Lambda}$ in $A$. We write 
\[
\rsw_n(\chi)=\frac{\alpha}{\pi^n}=\frac{\sum_{I}a_Id\ol{x_{i_1}}\wedge\dots\wedge d\ol{x_{i_q}}}{\pi^n}
\]
where $I=\{i_1,\dots,i_q\}\subset \Lambda$. 

Then, we have $\sw(\chi|_{K_{\mathbf{x},i,J}})\le n-1$. 
Put
\[
\rsw_{n-1}(\chi|_{K_{\mathbf{x},i,J}})=\frac{\alpha'+\beta'\wedge d\log \pi}{\pi^{n-1}}
\]
where $(\alpha',\beta')\in \Omega^{q}_{k_{\mathbf{x},i,J}}\oplus \Omega^{q-1}_{k_{\mathbf{x},i,J}}$.

\begin{enumerate}
    \item Let
    \[
    \gamma(\chi)_{\mathbf{x}}=s_{\mathbf{x}}(\alpha)+\beta_{\psi,\mathbf{x}}\wedge w\pi\in  \bigwedge^q H_1(L_{k^{1/p}/A}).
    \]
     Then the image of $\gamma(\chi)_{\mathbf{x}}$ under the map
    \[
    \bigwedge^qH_1(L_{k^{1/p}/A})\lra  \bigwedge^qH_1(L_{k^{1/p}_{\mathbf{x},i,J}/A_{\mathbf{x},i,J}})
    \]
    is equal to $\beta'\wedge w\pi$ for any $(i,J)$. 

    \item $\gamma(\chi)_{\mathbf{x}}$ is independent of the choice of $\mathbf{x}$. 
\end{enumerate}
\end{prop}

\begin{proof}
(1) For brevity, we write $K', A', k'$ for $K_{\mathbf{x},i, J}, A_{\mathbf{x},i,J}, k_{\mathbf{x},i, J}$.
The map $\Omega^q_k\to \Omega^q_{k'}$ is the zero map. 
By the functoriality of the refined Swan conductor, we have $\rsw_n(\chi|_{K'})=0$ and $\sw(\chi|_{K'})< n$. 
Let $\psi=\{\chi|_{\tilde{K}}, 1+\pi^{n-1}T\}\in H^{q+1}(\tilde{K})$. If $\rsw_{n-1}(\chi|_{K'})\ne 0$, then $\psi|_{\widetilde{K'}}\ne 0\in H^{q+1}(\widetilde{K'})$.

By Lemma \ref{lem:beta} and Lemma \ref{lem:alpha}, we have  
\[
\begin{aligned}
\psi|_{\widetilde{K'}}
&=
\delta_{\alpha,\mathbf{x}}|_{\widetilde{K'}}
+
\psi_{\alpha,\mathbf{x}}|_{\widetilde{K'}}
\\
&=
\lambda_{\widetilde{A'}}^{(2)}(T\alpha_{\mathbf{x},i,J})
+
\lambda_{\widetilde{A'}}^{(2)}
(T\beta_{\psi,\mathbf{x}}).
\end{aligned}
\]
The uniqueness in Theorem \ref{thm:kato} gives
\begin{equation}\label{beta'mix}
\beta'=\alpha_{\mathbf{x},i,J}+\beta_{\psi,\mathbf{x}}.
\end{equation}

Under the canonical map
$H_1(L_{k^{1/p}/A})\to H_1(L_{k'^{1/p}/A'})$,
the element $wx_i$ is mapped to $u_i^{p}w\pi$.

(2) We show that $\gamma(\chi)_{\mathbf{x}}=s_{\mathbf{x}}(\alpha)+\beta_{\psi,\mathbf{x}}\wedge w\pi$ is independent of the choice of $\mathbf{x}$. Let $\mathbf{x}$ and $\mathbf{y}$ be two lifted $p$-bases of $A$,
and write
\[
\rsw_n(\chi)=\frac{\alpha}{\pi^n}.
\]
Let $\widetilde\alpha_{\mathbf{x}}$ and
$\widetilde\alpha_{\mathbf{y}}$ be the lifts of $\alpha$ to $\Omega^q_A$
associated with $\mathbf{x}$ and $\mathbf{y}$, respectively.
Since they have the same image in $\Omega_k^q$, there exists
$\theta\in\Omega_k^{q-1}$ such that
\begin{equation}\label{eq:diffalpha}
\widetilde\alpha_{\mathbf{y}}
-\widetilde\alpha_{\mathbf{x}}
=
\widetilde\theta\wedge d\pi
\in \Omega_A^q\otimes_A k,
\end{equation}
where $\widetilde\theta$ is any lift of $\theta$ in $\Omega^{q-1}_A$.

If $\ch K=p>0$, let $\delta_A$ be the map of
Lemma \ref{lem:deltaeq}.
If $\ch K=0$, put
\[
\delta_A=
[K_\mu:K]^{-1}
\Cor_{\widetilde K_\mu/\widetilde K}
\circ\delta_{A,\mu},
\]
where $\delta_{A,\mu}$ is the map of Lemma \ref{lem:deltamix}.
In both cases, we have
\[
\delta_A(\widetilde\theta\wedge d\pi)
=
\lambda_{\widetilde{A}}^{(2)}(T\theta).
\]

Consequently,
\[
\delta_{\alpha,\mathbf{y}}(T)
-\delta_{\alpha,\mathbf{x}}(T)
=
\lambda_{\widetilde{A}}^{(2)}(T\theta).
\]
By the defining property and uniqueness of
$\beta_{\psi,\mathbf{x}}$ and $\beta_{\psi,\mathbf{y}}$,
we have 
\[
\beta_{\psi,\mathbf{y}}
=
\beta_{\psi,\mathbf{x}}-\theta.
\]
By \eqref{eq:diffalpha}, we have 
\[
s_{\mathbf{y}}(\alpha)-s_{\mathbf{x}}(\alpha)
=
\theta\wedge w\pi.
\]
Hence,  
\[
\begin{aligned}
&s_{\mathbf{y}}(\alpha)
+s_{\mathbf{y}}(\beta_{\psi,\mathbf{y}})\wedge w\pi\\
=&
s_{\mathbf{x}}(\alpha)
+s_{\mathbf{x}}(\theta)\wedge w\pi
+s_{\mathbf{x}}(\beta_{\psi,\mathbf{x}}-\theta)\wedge w\pi\\
=&
s_{\mathbf{x}}(\alpha)
+s_{\mathbf{x}}(\beta_{\psi,\mathbf{x}})\wedge w\pi.
\end{aligned}
\]

\end{proof}

\begin{remark}\label{rmk:zeta}
Under the assumptions of Proposition \textup{\ref{prop:mix}},
suppose that $\ch K=0$.
Then $\delta_{\alpha,\mathbf{x}}$ is independent of
the choice of a primitive $p$-th root of unity.
Indeed, by Proposition \textup{\ref{prop:mix} (1)}, the image of
$\gamma(\chi)_{\mathbf{x}}$ over $K_{\mathbf{x},i,J}$
is independent of this choice for every $(i,J)$.
Hence $\gamma(\chi)_{\mathbf{x}}$ is also independent of this choice by
Lemma \textup{\ref{lem:glue}}.
The assertion follows from \textup{\eqref{eq:exseqH1}} and \textup{\eqref{eq:psi}}.
\end{remark}

Next, we treat the exceptional case. Let $Z_1\Omega^q_k\subset \Omega^q_k$ be the subset consisting of closed forms. Let $C\colon Z_1\Omega^q_k\to \Omega^q_k$ denote the Cartier operator. 

\begin{lemma}\label{lem:omega}
    Suppose $p=2$. Let $\chi\in H^q(K)$. Suppose that $\sw(\chi)=2$ and $\chi$ is of type II. Fix a lifted $2$-basis $\mathbf{x}=(x_i)_{i\in\Lambda}$
in $A$. Let
    \[
    \rsw_2(\chi)=\frac{\alpha}{\pi^2}=\frac{\sum_{I}a_Id\ol{x_{i_1}}\wedge\dots\wedge d\ol{x_{i_q}}}{\pi^2}
    \]
    where $a_I\in k$. 
\begin{enumerate}
    \item Suppose that either $\ch K=2$, or $\ch K=0$ with $v_K(2)>1$. There exists $\varepsilon\in \Omega^{q-1}_k$ such that $d\varepsilon=\alpha$.

    \item Suppose $\ch K=0$ and $v_K(2)=1$. There exists $\varepsilon_{\mathbf{x}}\in \Omega^{q-1}_k$ such that 
\[
d\varepsilon_{\mathbf{x}}=\alpha+\overline{\frac{4}{\pi^2}}\sum_Ia_I^2\ol{x_{i_1}}\cdots\ol{x_{i_q}}d\ol{x_{i_1}}\wedge\cdots\wedge d\ol{x_{i_q}}. 
\] 
    
\end{enumerate}

\end{lemma}

\begin{proof}
By \cite[Lemma 2.17]{BN23}, $\alpha$ is a closed form, so $C(\alpha)$ is defined. 
Since we have 
\[
\{2\chi, 1+\pi^2T\}=\{\chi,1+2\pi^2 T+ \pi^4 T^2\}=0, 
\]
the Swan conductor of $2\chi$ is 1 or 0. 

    (1) We have 
    \[
    \{2\chi, 1+ \pi T\}=\{\chi, 1+\pi^2 T^2\}=\lambda_\pi(\alpha T^2,0)=\lambda_\pi(C(\alpha) T,0).
    \]
    For the first equality, we use the assumption. 
 If $\sw(2\chi)=1$, then $2\chi$ is of type I by Lemma \ref{lem:IIp|n}. This is a contradiction. Hence we have $C(\alpha)=0$. 

    (2) We have 
    \[
    \{2\chi, 1+\pi T\}=\{\chi,1+2\pi T+\pi^2T^2\}=\lambda_\pi\bigl(\alpha\bigl(\overline{\frac{2}{\pi}}T+T^2\bigr),0\bigr)=\lambda_\pi\bigl(\bigl(\overline{\frac{2}{\pi}}\alpha+C(\alpha)\bigr) T,0\bigr)
    \]
    If $\sw(2\chi)=1$, then $2\chi$ is of type I by Lemma \ref{lem:IIp|n}. This is a contradiction. Hence we have $C(\alpha)+\frac{2}{\pi}\alpha=C(\alpha+\overline{\frac{4}{\pi^2}}\sum_Ia_I^2\ol{x_{i_1}}\cdots\ol{x_{i_q}}d\ol{x_{i_1}}\wedge\cdots\wedge d\ol{x_{i_q}})=0$. 
\end{proof}

\begin{definition}\label{def:deltaexcep}
    Suppose $p=2$. Fix a lifted $p$-basis $\mathbf{x}=(x_i)_{i\in \Lambda}$ in $A$. Let $\chi$ and $\alpha$ be as in Lemma \textup{\ref{lem:omega}}. Let 
    \[
\alpha=\sum_{I}a_Id\ol{x_{i_1}}\wedge\dots\wedge d\ol{x_{i_q}}
    \]
    where $a_I\in k$. For each $I$ with $a_I\ne 0$, fix a lift
$\widetilde a_I\in A$ of $a_I$. Let
\[
\widetilde{\alpha}=\sum_{I}\widetilde{a_I}dx_{i_1}\wedge\dots\wedge dx_{i_q} \in \Omega^q_A.
\]
Choose $\varepsilon$ or $\varepsilon_{\mathbf{x}}$
as in Lemma \textup{\ref{lem:omega}}.
In case \textup{(1)} of Lemma \textup{\ref{lem:omega}}, we also write
$\varepsilon_{\mathbf{x}}=\varepsilon$.
\begin{enumerate}
    \item Suppose $\ch K=2$. We define $\delta_{\alpha,\mathbf{x}}(T)$ to be 
    \[
    \delta_1(T\widetilde{\alpha}/\pi)+\lambda^{(2)}_{\widetilde{A}}(T^2\varepsilon)\in \ H^{q+1}_p(\widetilde{K})/\Image \lambda^{(1)}_{\widetilde{A}}
    \]
where $\delta_1$ is the map \eqref{eq:conn}.

\item Suppose $\ch K=0$ with $v_K(2)>1$. We define $\delta_{\alpha,\mathbf{x}}(T)$ to be 
    \[
    \delta_{A,\mu}(\widetilde{\alpha})+\lambda^{(2)}_{\widetilde{A}}(T^2\varepsilon)\in \ H^{q+1}_p(\widetilde{K})/\Image \lambda^{(1)}_{\widetilde{A}}
    \]
where $\delta_{A,\mu}$ is the map \eqref{eq:deltamap}.

\item Suppose $\ch K=0$ with $v_K(2)=1$. 
We define $\delta_{\alpha,\mathbf{x}}(T)$ to be 
\[
\sum_{I}\left\{1+\frac{4}{\pi}\widetilde{a}_Ix_{i_1}\cdots x_{i_q}T, x_{i_1},\dots, x_{i_q}\right\}+\lambda^{(2)}_{\widetilde{A}}(T^2\varepsilon_{\mathbf{x}})\in H^{q+1}_p(\widetilde{K})/\Image \lambda_{\widetilde{A}}^{(1)}
\]

\item Let $\psi\in H^{q+1}(\widetilde{K})$. We define $\psi_{\alpha,\mathbf{x}}(T)=\psi-\delta_{\alpha,\mathbf{x}}(T)\in H^{q+1}(\widetilde{K})/\Image \lambda^{(1)}_{\widetilde{A}}$. 

\end{enumerate}

\end{definition}

\begin{remark}
    We note that if $v_K(p)=1$, the definition of $\delta_{\alpha,\mathbf{x}}$ depends on the choice of $\mathbf{x}$. 
\end{remark}
\begin{lemma}\label{lem:betaexcep}
Suppose $p=2$. Let $\chi\in \fil_2 H^q(K)$. Suppose that $\chi$ is of type II and let
\[
\rsw_2(\chi)=\frac{\alpha}{\pi^2}
\]
where $\alpha\in \Omega^q_k$. 
Let $\psi=\{\chi, 1+\pi T\}$.
   There exists a unique
$\beta_{\psi,\mathbf{x}}\in\Omega_k^{q-1}$
such that
\begin{equation}
\lambda^{(2)}_{\widetilde A}
(T\beta_{\psi,\mathbf{x}})
=
\psi_{\alpha,\mathbf{x}} \in  H^{q+1}(\widetilde{K})/\Image(\lambda^{(1)}_{\widetilde{A}}). 
\end{equation}
\end{lemma}

    \begin{proof}
    By the proof of Lemma \ref{lem:omega}, we have
$\sw(2\chi)=0$.
    We have $\psi_{\alpha,\mathbf{x}}\in \fil_0H_p^{q+1}(\widetilde K)/
\Image\lambda_{\widetilde{A}}^{(1)}$      
as in Lemma \ref{lem:beta}. 

We have 
\begin{align*}
    &\{\chi, 1+\pi T_1\}+\{\chi,1+\pi T_2\}\\
    =&\{\chi, 1+\pi(T_1+T_2)+\pi^2T_1T_2\}\\
    \equiv&\{\chi, 1+\pi(T_1+T_2)\} \mod \Image\lambda^{(1)}
\end{align*}
The last congruence holds since $\chi$ is of type II and $\sw(\chi)=2$. Similarly, we have 
\begin{align*}
    &\{\chi, 1+\pi T_1, T_1\}+\{\chi,1+\pi T_2,T_2\}\\
    =&-\{\chi, 1+\pi(T_1+T_2)+\pi^2T_1T_2,-\pi\}\\
    \equiv&-\{\chi, 1+\pi(T_1+T_2),-\pi\}-\lambda^{(2)}(\alpha T_1T_2)\mod \Image\lambda^{(1)}.
\end{align*}
We have 
\begin{align*}
    &\{\lambda^{(2)}(T_1^2\varepsilon),T_1\}+\{\lambda^{(2)}(T_2^2\varepsilon),T_2\}\\
    =&\lambda^{(2)}(T_1^2\varepsilon\wedge d\log T_1)+\lambda^{(2)}(T_2^2\varepsilon\wedge d\log T_2)\\
    =&\lambda^{(2)}((T_1+T_2)^2\varepsilon\wedge d\log (T_1+T_2))+\lambda^{(2)}(T_1T_2d\varepsilon)
\end{align*}
where the last equality follows from $\lambda^{(2)}(d(T_1T_2\varepsilon))=0$. 

Next, suppose $\ch K=0$ with $v_K(2)=1$. Then we have 

\begin{align*}
&\sum_{I}\left\{1+\frac{4}{\pi}\widetilde{a}_Ix_{i_1}\cdots x_{i_q}T_1, x_{i_1},\dots, x_{i_q},T_1\right\}+\sum_{I}\left\{1+\frac{4}{\pi}\widetilde{a}_Ix_{i_1}\cdots x_{i_q}T_2, x_{i_1},\dots, x_{i_q},T_2\right\}\\
=&-\sum_{I}\left\{1+\frac{4}{\pi}\widetilde{a}_Ix_{i_1}\cdots x_{i_q}(T_1+T_2), x_{i_1},\dots, x_{i_q},T_1+T_2\right\}\\
&\quad -\sum_I\left\{1+\frac{16}{\pi^2}\widetilde{a}_I^2x_{i_1}^2\cdots x_{i_q}^2T_1T_2, x_{i_1},\dots, x_{i_q}, -\frac{4}{\pi}\widetilde{a}_I x_{i_1}\cdots x_{i_q}\right\}\\
\equiv&-\sum_{I}\left\{1+\frac{4}{\pi}\widetilde{a}_Ix_{i_1}\cdots x_{i_q}(T_1+T_2), x_{i_1},\dots, x_{i_q}, T_1+T_2\right\}-\lambda^{(2)}(T_1T_2\omega)\mod \Image \lambda^{(1)}
\end{align*}
where $\omega=\overline{\frac{4}{\pi^2}}\sum_Ia_I^2\ol{x_{i_1}}\cdots\ol{x_{i_q}}d\ol{x_{i_1}}\wedge\cdots\wedge d\ol{x_{i_q}}$. 

Hence the residue of $\psi_{\alpha,x}$ satisfies both conditions
of Lemma \ref{lem:kato}, and the assertion follows from Lemma \ref{lem:inj} and Lemma \ref{lem:kato}. 
\end{proof}

\begin{prop}\label{prop:mixexcep}
   Suppose that $\chi\in H^1(K)$ is of type II. Let $n$ be the Swan conductor of $\chi$. Suppose that $(p,n)= (2,2)$. 
Fix a lifted $p$-basis $\mathbf{x}=(x_i)_{i\in \Lambda}$ in $A$. We write 
\[
\rsw_2(\chi)=\frac{\alpha}{\pi^2}=\frac{\sum_{i}a_id\bar{x}_{i}}{\pi^2}. 
\]

Then, we have $\sw(\chi|_{K_{\mathbf{x},i,\varnothing}})\le 1$. 
Put
\[
\rsw_{1}(\chi|_{K_{\mathbf{x},i,\varnothing}})=\frac{\alpha'+\beta' d\log \pi}{\pi}
\]
where $(\alpha',\beta')\in \Omega^{1}_{k_{\mathbf{x},i,\varnothing}}\oplus {k_{\mathbf{x},i,\varnothing}}$.

\begin{enumerate}
    \item Let
    \[
    \gamma(\chi)_{\mathbf{x}}=s_{\mathbf{x}}(\alpha)+(\beta_{\psi,\mathbf{x}}+\sqrt{\varepsilon_{\mathbf{x}}})w\pi\in  H_1(L_{k^{1/2}/A}).
    \]
     Then the image of $\gamma(\chi)_{\mathbf{x}}$ under the map
    \[
    H_1(L_{k^{1/2}/A})\lra H_1(L_{k^{1/2}_{\mathbf{x},i,\varnothing}/A_{\mathbf{x},i,\varnothing}})
    \]
    is equal to $\beta' w\pi$.
In particular, $\gamma(\chi)_{\mathbf{x}}$ is independent
of the choice of $\varepsilon_{\mathbf{x}}$.

    \item $\gamma(\chi)_{\mathbf{x}}$ is independent of the choice of $\mathbf{x}$. 
\end{enumerate}

\end{prop}

\begin{proof}
(1) For brevity, we write $K', A', k'$ for $K_{\mathbf{x},i, \varnothing}, A_{\mathbf{x},i,\varnothing}, k_{\mathbf{x},i, \varnothing}$. 
Since the map $\Omega_k^1\to\Omega_{k'}^1$ is zero, we have $\sw(\chi|_{K'})\leq 1$ by the functoriality of the refined Swan conductor.

Since $k^{1/2}\subset k'=k^{1/2}(u_i)$, we have
\[
\lambda_{\widetilde A'}^{(2)}
(T^2\varepsilon_{\mathbf x})
=
\lambda_{\widetilde A'}^{(2)}
(T\sqrt{\varepsilon_{\mathbf x}}).
\]
By the same computation as in the proof of
Lemma \ref{lem:alpha}, we have 
\[
\delta_{\alpha,\mathbf{x}}|_{\widetilde{K'}}
=
\lambda_{\widetilde A'}^{(2)}
\left(T(a_i u_i^2+\sqrt{\varepsilon_{\mathbf x}})\right).
\]
Combining this with Lemma \ref{lem:betaexcep}, we have 
\[
\beta'=a_i u_i^2+\beta_{\psi,\mathbf x}
+\sqrt{\varepsilon_{\mathbf x}}.
\]
Since the image of $wx_i$ in $H_1(L_{k'^{1/2}/A'})$ is $u_i^2w\pi$, the assertion follows. This also shows that $\gamma(\chi)_{\mathbf{x}}$ is independent
of the choice of $\varepsilon_{\mathbf{x}}$.

(2) We show that
\[
\gamma(\chi)_{\mathbf{x}}
=s_{\mathbf{x}}(\alpha)
+(\beta_{\psi,\mathbf{x}}
+\sqrt{\varepsilon_{\mathbf{x}}})w\pi
\]
is independent of the choice of $\mathbf{x}$.
Let $\mathbf{x}$ and $\mathbf{y}$ be two lifted
$2$-bases of $A$.
Since $s_{\mathbf{x}}(\alpha)$ and
$s_{\mathbf{y}}(\alpha)$ have the same image in
$\Omega_k^1\otimes_k k^{1/2}$, there exists a unique
$\theta\in k^{1/2}$ such that
\[
s_{\mathbf{y}}(\alpha)-s_{\mathbf{x}}(\alpha)
=\theta w\pi
\]
by the exact sequence \eqref{eq:exseqH1}.

Let $\varphi\colon H_1(L_{k^{1/2}/A})
\to H_1(L_{k'^{1/2}/A'})$ be the natural map.
Put $\alpha=\sum_j b_j\,d\bar y_j$.
Since $k^{1/2}\subset k'$, for each $j$ we can write
$y_j=z_j^2+\pi h_j$ with $z_j\in A'^\times$
and $h_j\in A'$.
Then we have $\varphi(wy_j)=\bar h_jw\pi$ and hence
\[
\varphi(s_{\mathbf{y}}(\alpha))
=\left(\sum_j b_j\bar h_j\right)w\pi.
\]
Since $\varphi(s_{\mathbf{x}}(\alpha))=a_i u_i^2w\pi$,
we have
\[
\theta=\sum_j b_j\bar h_j-a_i u_i^2.
\]
We compute the restriction of
$\delta_{\alpha,\mathbf{y}}(T)$ to $\widetilde K'$.
Let $\tilde b_j\in A$ be a lift of $b_j$.

Suppose $\ch K=2$. We have
\[
\frac{\tilde b_jT}{\pi}dy_j
=\tilde b_jTh_jd\log\pi+\tilde b_jTdh_j.
\]
Suppose that $\ch K=0$. We have
\[
\left\{1+\frac{4}{\pi}\tilde b_jy_jT,y_j\right\}
=\left\{1+\frac{4}{\pi}\tilde b_jy_jT,
1+\frac{\pi h_j}{z_j^2}\right\}.
\]
If $h_j\in\pi A'$, the right-hand side vanishes
by Lemma \ref{lem:sym1}.
If $h_j\in A'^\times$,
Lemma \ref{lem:sym1} and Lemma \ref{lem:sym2} give
\[
\begin{aligned}
\left\{1+\frac{4}{\pi}\tilde b_jy_jT,
1+\frac{\pi h_j}{z_j^2}\right\}&=\left\{1+4\tilde b_j\frac{y_j}{z_j^2}h_jT,
-\frac{\pi h_j}{z_j^2}\right\}\\
&\equiv\lambda_{\widetilde A'}^{(2)}(Tb_j\bar h_j)
\mod \Image\lambda_{\widetilde A'}^{(1)},
\end{aligned}
\]
where the last congruence follows from $\overline{y_j/z_j^2}=1$.

Hence we have 
\[
\delta_{\alpha,\mathbf{y}}|_{\widetilde K'}
=\lambda_{\widetilde A'}^{(2)}
\left(T\sum_j b_j\bar h_j
+T^2\varepsilon_{\mathbf{y}}\right).
\]
By Lemma \ref{lem:betaexcep}, we have 
\[
\beta'=\sum_j b_j\bar h_j+\beta_{\psi,\mathbf{y}}
+\sqrt{\varepsilon_{\mathbf{y}}}.
\]
Comparing this with (1), we have
\[
\beta_{\psi,\mathbf{y}}+\sqrt{\varepsilon_{\mathbf{y}}}
=\beta_{\psi,\mathbf{x}}+\sqrt{\varepsilon_{\mathbf{x}}}
-\theta.
\]
Consequently, we have 
\[
\begin{aligned}
\gamma(\chi)_{\mathbf{y}}
&=s_{\mathbf{y}}(\alpha)
+(\beta_{\psi,\mathbf{y}}
+\sqrt{\varepsilon_{\mathbf{y}}})w\pi\\
&=s_{\mathbf{x}}(\alpha)+\theta w\pi
+(\beta_{\psi,\mathbf{x}}
+\sqrt{\varepsilon_{\mathbf{x}}}-\theta)w\pi\\
&=\gamma(\chi)_{\mathbf{x}}.
\end{aligned}
\]

\end{proof}

 \begin{remark}
For $q\geq 2$, the construction does not extend
functorially to the case $(p,n)=(2,2)$
(see Remark \textup{\ref{rmk:excep}}).
\end{remark}

\subsection{Characteristic form}

In the rest of the paper, we assume that $q=1$ or $(p,n)\ne (2,2)$. 

\begin{definition}\label{def:char}
    Let $n\geq 2$ and let
$\chi\in\fil'_nH^q(K)$. Assume that $q=1$ or $(p,n)\ne (2,2)$.
    \begin{enumerate}
        \item Suppose that $\sw(\chi)\le n-1$. Let
        \[
        \rsw_{n-1}(\chi)=\frac{\alpha+\beta\wedge d\log\pi}{\pi^{n-1}}
        \]
        where $\alpha\in \Omega^q_k,\beta\in \Omega^{q-1}_k$. Then, we define 
        \begin{equation}\label{charformI}
        \ch_n(\chi)=\frac{\beta\wedge w\pi}{\pi^n}. 
        \end{equation}

        \item Suppose that $\sw(\chi)=\dt(\chi)=n$. We define
        \begin{equation}\label{charformII}
        \ch_n(\chi)=\frac{\gamma(\chi)}{\pi^n}
        \end{equation}
        where $\gamma(\chi)$ is defined in Proposition \textup{\ref{prop:mix}} and Proposition \textup{\ref{prop:mixexcep}}. 
    \end{enumerate}
    If $\dt(\chi)=n$, we call $\ch_n(\chi)$ the characteristic form of $\chi$.  
\end{definition}

\begin{remark}
    The element defined in \eqref{charformI} is the image of $\rsw_{n-1}(\chi)$ under the composition of the maps
    \begin{equation}\label{eq:residue}
    \Omega^q_k(\log)\xrightarrow{\res}\Omega^{q-1}_k\lra \bigwedge^{q} H_1(L_{k^{1/p}/A})\otimes_{A}\frakm_K^{-1}.
    \end{equation}
    The second map is defined by sending $\beta$ to $\beta\wedge w\pi\otimes \pi^{-1}$. 
\end{remark}

\begin{remark}\label{prop:gammapi}
The characteristic form is independent of the choice of uniformizer. 
To make the dependence on the uniformizer explicit, let $\gamma_\pi(\chi)$ denote the element constructed using $\pi$. 
Let $\pi, \pi'$ be uniformizers of $K$ and write $\pi=u\pi'$ where $u\in A^\times$. Then, we have
\[
\gamma_{\pi'}(\chi)=\bar u^{-n}\gamma_\pi(\chi).
\]
Indeed, we have
$\delta_{\alpha',\mathbf x,\pi'}(T)=\delta_{\alpha,\mathbf x,\pi}(u^{1-n}T)
 $ where $\alpha'=\bar u^{-n}\alpha$. If $(p,n)=(2,2)$, we take
$\varepsilon'_{\mathbf x}=\bar u^{-2}\varepsilon_{\mathbf x}$.
\end{remark}

\begin{prop}\label{prop:charform}
    Let $n\ge 2$. Assume $q=1$ or $(p,n)\ne (2,2)$. The characteristic form defines an injective homomorphism
    \[
    \ch_n\colon\gr'_n H^q(K)\lra \mathfrak{m}_K^{-n}/\mathfrak{m}_K^{-n+1}\otimes_k \bigwedge^q H_1(L_{k^{1/p}/A}). 
    \]
\end{prop}

\begin{proof}
First, we prove additivity.
We may assume that
$\mathrm{fil}'_nH^q(K)\neq\mathrm{fil}_{n-1}H^q(K)$.
In particular, we have $\Omega_k^q\neq 0$ and hence
$[k:k^p]\geq p^q$.

Fix a lifted $p$-basis $\mathbf{x}$ in $A$.
Fix $(i,J)$ and put $K'=K_{\mathbf{x},i,J}$.
For $\chi\in\mathrm{fil}'_nH^q(K)$, we have
$\sw(\chi|_{K'})\leq n-1$. Put
\[
\rsw_{n-1}(\chi|_{K'})
=\frac{\alpha'+\beta'\wedge d\log\pi}{\pi^{n-1}}.
\]
Then we have
\[
\varphi_{i,J}(\pi^n\ch_n(\chi))
=\beta'\wedge w\pi.
\]
Indeed, this follows from Proposition \ref{prop:mix} and Proposition \ref{prop:mixexcep}
if $\sw(\chi)=n$, and from \eqref{charformI} and Lemma \ref{lem:rswfunc} if $\sw(\chi)<n$.
Since $\rsw_{n-1}$ is additive,
the additivity of $\ch_n$ follows
from Lemma \ref{lem:glue}.

Next, we prove injectivity.
Let $\chi\in\fil'_nH^q(K)$ and suppose that
$\dt(\chi)=n$.
If $\chi$ is of type I, we have
$\ch_n(\chi)\ne 0$ by \eqref{eq:exseqH1} and \eqref{charformI}.
If $\chi$ is of type II, the same assertion follows
from Proposition \ref{prop:mix}, Proposition \ref{prop:mixexcep} and \eqref{eq:exseqH1}.
\end{proof}

\section{Functoriality}
Let $K$ be a henselian discrete valuation field with valuation ring $A$ and residue field $k$ of positive characteristic $p>0$.

\begin{prop}\label{prop:IItoI}
Let $n\ge 2$ and $\chi\in \fil'_n H^q(K)$. Suppose that $\chi$ is of type II. Assume $q=1$ or $(p,n)\ne (2,2)$. Then the composite map 
\begin{equation}\label{eq:IItoI}
\mathfrak{m}_K^n/\mathfrak{m}_K^{n+1}\xrightarrow{\ch_n(\chi)} \bigwedge^qH_1(L_{k^{1/p}/A}) \lra \Omega^q_k\otimes_k k^{1/p}
\end{equation}
is equal to $\rsw_n(\chi)$. Here, the second map is induced by the map in \eqref{eq:exseqH1}. 
\end{prop}

\begin{proof}
If $\dt(\chi)<n$, we have $\ch_n(\chi)=\rsw_n(\chi)=0$.
Suppose that $\dt(\chi)=n$. Let
\[
\rsw_n(\chi)=\frac{\alpha}{\pi^n},
\]
where $\alpha\in\Omega_k^q$.
By Proposition \ref{prop:mix}, Proposition \ref{prop:mixexcep} and \eqref{eq:exseqH1},
the image of $\gamma(\chi)$ under
\[
\bigwedge^q H_1(L_{k^{1/p}/A})
\lra \Omega_k^q\otimes_k k^{1/p}
\]
is equal to $\alpha$.
\end{proof}

\begin{prop}\label{prop:func}
   Let $n\ge 2$. Let $L/K$ be a field extension of ramification index $e$. Let $B$ and $l$ be the valuation ring and the residue field of $L$, respectively.
    The diagram
    \[
    \xymatrix{
\gr'_n H^q(K)\ar[r]\ar[d]&\mathfrak{m}_K^{-n}/\mathfrak{m}_K^{-n+1} \otimes_k \bigwedge^q H_1(L_{k^{1/p}/A})\ar[d]\\
\gr'_{en} H^q(L)\ar[r]& \mathfrak{m}_{L}^{-en}/\mathfrak{m}_L^{-en+1} \otimes_{l} \bigwedge^q H_1(L_{{l}^{1/p}/B})
    }
    \]
    is commutative.
\end{prop}
\begin{proof}
Let $\chi\in \fil'_n H^q(K)$. Let $\pi'$ be a uniformizer of $L$ and let $\pi=a\pi'^e$ with $a\in B^\times$. 
 First, suppose that $\chi\in \fil_{n-1} H^q(K)$. 
    Put 
    \[
    \rsw_{n-1}(\chi)=\frac{\alpha+\beta\wedge d\log \pi}{\pi^{n-1}}
    \]
    where $\alpha\in\Omega^q_k, \beta\in \Omega^{q-1}_k$. Then we have
    \[
    \ch_{n}(\chi)=\frac{\beta\wedge w\pi}{\pi^{n}}.
    \]
    By the functoriality of the refined Swan conductor, we have 
    \[
    \rsw_{en-e}(\chi|_{L})=\frac{\alpha'+\beta'\wedge d\log \bar a+e\beta'\wedge d\log \pi'}{a^{n-1}\pi'^{en-e}}
    \]
    where $\alpha',\beta'$ are the images of $\alpha,\beta$ in $\Omega^q_{l}, \Omega^{q-1}_{l}$. 

    If $e>1$, we have $\ch_{en}(\chi|_{L})=0$. On the other hand, the image of $w\pi$ is also zero. If $e=1$, we have 
    \[
    \ch_{n}(\chi|_{L})=\frac{\beta'\wedge w\pi}{\pi^{n}}
    \]
    and this is the image of $\ch_n(\chi)$.

Next, suppose that $\chi$ is of type II and $\dt(\chi)=n$. 
Let
\[
\rsw_n(\chi)=\frac{\alpha}{\pi^n},\qquad \ch_n(\chi)=\frac{\gamma(\chi)}{\pi^n}.
\]
We first consider the case where $(p,n)\ne (2,2)$.
Fix a lifted $p$-basis $\mathbf{x}$ in $A$. By Proposition \ref{prop:mix}, we have 
\[
\gamma(\chi)=s_{\mathbf{x}}(\alpha)+\beta_{\psi,\mathbf{x}}\wedge w\pi.
\]
 Fix a lifted $p$-basis $\mathbf{y}$ in $B$. There exists $\theta\in \Omega^{q-1}_l$ such that
\begin{equation}\label{eq:3.3}
\widetilde\alpha|_L=\widetilde{\alpha|_L}+\widetilde\theta\wedge d\pi'\in \Omega^q_B\otimes_B l
\end{equation}
where the tildes denote the lifts chosen as in Definition \ref{def:delta}. Then we have 
\begin{equation}\label{eq:3.4}
s_{\mathbf{x}}(\alpha)|_L=s_{\mathbf{y}}(\alpha|_L)+\theta \wedge w\pi'\in \bigwedge^q H_1(L_{l^{1/p}/B}).
\end{equation}
By Definition \ref{def:delta} and Lemma \ref{lem:beta}, we have
\begin{equation}\label{eq:3.1}
\{\chi,1+\pi^{n-1}T\}=
\delta_{\alpha,\mathbf{x}}(T)+\lambda^{(2)}_{\widetilde{A}}( T\beta_{\psi,\mathbf{x}})
\mod \Image\lambda^{(1)}.
\end{equation}
Hence we have 
\begin{equation}\label{eq:3.1.2}
\{\chi|_L,1+a^{n-1}\pi'^{en-e}T\}=
\delta_{\alpha,\mathbf{x}}(T)|_L+\lambda^{(2)}_{\widetilde{B}}( eT\beta_{\psi,\mathbf{x}}|_L) \mod \Image\lambda^{(1)}.
\end{equation}

Let $T'=T+a^{1-n}\pi'^{e-1}S$. We compute the difference between \eqref{eq:3.1.2} with $T$ replaced by $T'$ and the original equation \eqref{eq:3.1.2}. For the left-hand side, we have 
\begin{align*}
    &\{\chi|_L,1+a^{n-1}\pi'^{en-e}T'\}-\{\chi|_L,1+a^{n-1}\pi'^{en-e}T\}\\
    =&\{\chi|_L,1+\frac{\pi'^{en-1}S}{1+a^{n-1}\pi'^{en-e}T}\}\\
=&\{\chi|_L,1+\pi'^{en-1}S\}.
\end{align*}
If $\ch K=p>0$, we have 
\begin{align*}
    &\delta_{\alpha,\mathbf{x}}(T+a^{1-n}\pi'^{e-1}S)|_L-\delta_{\alpha,\mathbf{x}}(T)|_L=\delta_1\left(\frac{S(\widetilde{\alpha|_L}+\widetilde\theta\wedge d\pi')}{a^n\pi'}\right).  
\end{align*}
Suppose $\ch K=0$. For simplicity, we assume that $\mu_p\subset K$.
The general case follows from the same computation
on each field factor of $K_\mu\otimes_K L$, the base change formula for corestriction and the independence of the choice of
a primitive $p$-th root of unity in
Remark \ref{rmk:zeta}. We have 
\begin{align*}
    \delta_{\alpha,\mathbf{x}}(T+a^{1-n}\pi'^{e-1}S)|_L-\delta_{\alpha,\mathbf{x}}(T)|_L&=\sum_I\left\{1-\frac{p(\zeta-1)}{a^n\pi'}\widetilde{a_I}x_{i_1}\dots x_{i_q}S, x_{i_1},\dots,x_{i_q}\right\} \otimes \check\zeta\\
    &=\delta_B(a^{-n}(\widetilde{\alpha|_L}+\widetilde\theta\wedge d\pi')). 
\end{align*}
We have 
\begin{align*}
\lambda^{(2)}(eT'\beta_{\psi,\mathbf{x}}|_L)-\lambda^{(2)}( eT\beta_{\psi,\mathbf{x}}|_L)
=0 \mod \Image\lambda^{(1)}
\end{align*}
if $e>1$ and 
\begin{align*}
\lambda^{(2)}(T'\beta_{\psi,\mathbf{x}}|_L)-\lambda^{(2)}(T\beta_{\psi,\mathbf{x}}|_L)
=\lambda^{(2)}(a^{1-n}S\beta_{\psi,\mathbf{x}}|_L) \mod \Image\lambda^{(1)}
\end{align*}
if $e=1$.

First, suppose that $\alpha|_L\ne 0$. Then $\chi|_L$ is of type II.
By Proposition \ref{prop:mix}, we have 
\[
\gamma(\chi|_L)=a^{-n}(s_{\mathbf{y}}(\alpha|_L)+\theta\wedge w\pi')
\]
if $e>1$ and 
\begin{equation*}
\gamma(\chi|_L)=a^{-n}(s_{\mathbf{y}}(\alpha|_L)+(\theta+a\beta_{\psi,\mathbf{x}}|_L)\wedge w\pi')
\end{equation*}
if $e=1$. 
Therefore, we have 
\[
\ch_{en}(\chi|_L)=\frac{s_{\mathbf{y}}(\alpha|_L)+\theta\wedge w\pi'}{a^n\pi'^{en}}
\]
if $e>1$ and 
\[
\ch_{n}(\chi|_L)=\frac{s_{\mathbf{y}}(\alpha|_L)+(\theta+a\beta_{\psi,\mathbf{x}}|_L)\wedge w\pi'}{a^n\pi'^{n}}
\]
if $e=1$. The commutativity of the diagram follows from \eqref{eq:3.4} and $w\pi=e\pi'^{e-1}aw\pi'$.

Suppose that $\alpha|_L=0$. Then we have 
\[
\{\chi|_L, 1+\pi'^{en-1}S\}\equiv \lambda^{(2)}(S\bar a^{-n}\theta) \mod \Image \lambda^{(1)}
\]
if $e>1$ and 
\[
\{\chi|_L, 1+\pi'^{n-1}S\}\equiv \lambda^{(2)}(S\bar a^{-n}(\theta+\bar a\beta_{\psi,\mathbf{x}}|_L)) \mod \Image \lambda^{(1)}
\]
if $e=1$. 
Therefore, we have 
\[
\ch_{en}(\chi|_L)=\frac{\theta\wedge w\pi'}{a^n\pi'^{en}}
\]
if $e>1$ and 
\[
\ch_{n}(\chi|_L)=\frac{(\theta+\bar a\beta_{\psi,\mathbf{x}}|_L)\wedge w\pi'}{a^n\pi'^{n}}
\]
if $e=1$. 
If the coefficient of $w\pi'$ is not zero, $\chi|_L$ is of type I. Otherwise, we have $\dt(\chi|_L)<en$ and $\ch_{en}(\chi|_L)=0$. The commutativity of the diagram follows from \eqref{eq:3.4} and $w\pi=e\pi'^{e-1}aw\pi'$.

Finally, suppose that $(p,n)=(2,2)$, so $q=1$. 
If $e>1$, we have $2e>2$.
Since $T'=T+a^{-1}\pi'^{e-1}S\equiv T\mod{\pi'}$, the correction term
in Definition \ref{def:deltaexcep} is the same for $T$ and $T'$.
Hence the assertion follows from the same computation
as above, since the image of $w\pi$ is zero.

Suppose that $e=1$. We may take $\pi'=\pi$.
Fix a lifted $2$-basis $\mathbf{x}$ in $A$.
By Proposition \ref{prop:mixexcep}, we have
\[
\gamma(\chi)=s_{\mathbf{x}}(\alpha)
+(\beta_{\psi,\mathbf{x}}+\sqrt{\varepsilon_{\mathbf{x}}})w\pi.
\]
Fix a lifted $2$-basis $\mathbf{y}$ in $B$.
By \eqref{eq:exseqH1}, there exists $\theta\in l^{1/2}$ such that
\[
s_{\mathbf{x}}(\alpha)|_L
=s_{\mathbf{y}}(\alpha|_L)+\theta w\pi
\in H_1(L_{l^{1/2}/B}).
\]
Let $M=L(\sqrt{y_j}\mid j)$ and $\calO_M$ be the valuation ring.
Then $M/L$ has ramification index one and residue field
$l^{1/2}$.
Put $\alpha=\sum_i a_i\,d\bar{x}_i$.
For each $i$, we can write $x_i=z_i^2+\pi h_i$
with $z_i\in\mathcal{O}_M^\times$ and $h_i\in\mathcal{O}_M$.
Since $wy_j|_M=0$ and $wx_i|_M=\bar{h}_iw\pi$, we have
\[
\theta=\sum_i a_i\bar{h}_i.
\]
Since $\sw(\chi|_M)\leq 1$, we write
\[
\operatorname{rsw}_1(\chi|_M)
=\frac{\alpha'+\beta'\,d\log\pi}{\pi}.
\]
As in the proof of Proposition \ref{prop:mixexcep} (2), we have
\[
\beta'=\theta+\beta_{\psi,\mathbf{x}}
+\sqrt{\varepsilon_{\mathbf{x}}}.
\]

First, suppose that $\alpha|_L\neq 0$.
Then $\chi|_L$ is of type II.
Applying the same computation as above, we have 
\[
\gamma(\chi|_L)=s_{\mathbf{y}}(\alpha|_L)+\beta'w\pi.
\]
Therefore, we have
\[
\operatorname{char}_2(\chi|_L)
=\frac{s_{\mathbf{y}}(\alpha|_L)
+(\theta+\beta_{\psi,\mathbf{x}}
+\sqrt{\varepsilon_{\mathbf{x}}})w\pi}{\pi^2}.
\]

Suppose that $\alpha|_L=0$.
Then $\sw(\chi|_L)\leq 1$.
By the functoriality of the refined Swan conductor, we have
\[
\operatorname{char}_2(\chi|_L)
=\frac{\beta'w\pi}{\pi^2}
=\frac{(\theta+\beta_{\psi,\mathbf{x}}
+\sqrt{\varepsilon_{\mathbf{x}}})w\pi}{\pi^2}.
\]
In either case, the commutativity of the diagram follows.

\end{proof}

We summarize the results as follows.

\begin{thm}\label{main}
    Let $q\geq 1$ and let $p$ be a prime number.
There is a unique family of injections
\[\ch_n\colon\gr'_n H^q(K)
 \lra
 \frakm_K^{-n}/\frakm_K^{-n+1}\otimes_k
 \bigwedge^q H_1(L_{k^{1/p}/\calO_K})
\]
indexed by henselian discrete valuation fields $K$
of residue characteristic $p$ and integers $n\geq 2$
with $q=1$ or $(p,n)\ne(2,2)$,
satisfying the following two conditions.
    \begin{enumerate}
        \item Let $L/K$ be a field extension with finite ramification index $e$. Then, the following diagram is commutative:
        \[
    \xymatrix@C=5em{
\gr'_n H^q(K)\ar[r]^-{\ch_n}\ar[d]&\mathfrak{m}_K^{-n}/\mathfrak{m}_K^{-n+1} \otimes_{k} \bigwedge^q H_1(L_{k^{1/p}/\calO_{K}})\ar[d]\\
\gr'_{en} H^q(L)\ar[r]^-{\ch_{en}}& \mathfrak{m}_{L}^{-en}/\mathfrak{m}_{L}^{-en+1} \otimes_{l} \bigwedge^q H_1(L_{{l}^{1/p}/\calO_{L}})
    }
    \]
\item The following diagram is commutative. 
 \[
    \xymatrix@C=5em{
\gr_{n-1} H^q(K)\ar[r]^-{\rsw_{n-1}}\ar[d]&\mathfrak{m}_K^{-n+1}/\mathfrak{m}_K^{-n+2} \otimes_{k} \Omega^q_k(\log)\ar[d]^-{\eqref{eq:residue}}\\
\gr'_{n} H^q(K)\ar[r]^-{\ch_{n}}& \mathfrak{m}_{K}^{-n}/\mathfrak{m}_{K}^{-n+1} \otimes_{k} \bigwedge^q H_1(L_{{k}^{1/p}/\calO_{K}})
    }
    \]

This family of injections also satisfies the following condition.

    \item The following diagram is commutative.
 \[
    \xymatrix@C=5em{
\gr'_n H^q(K)\ar[r]^-{\ch_n}\ar[d]&\mathfrak{m}_{K}^{-n}/\mathfrak{m}_{K}^{-n+1} \otimes_{k} \bigwedge^q H_1(L_{{k}^{1/p}/\calO_{K}})\ar[d]^-{\eqref{eq:IItoI}}\\
\gr_{n} H^q(K)\ar[r]^-{\rsw_n}& \mathfrak{m}_K^{-n}/\mathfrak{m}_K^{-n+1} \otimes_{k}\Omega^q_k(\log)\otimes_k k^{1/p}
    }
    \]
    \end{enumerate}
\end{thm}

\begin{proof}
    The characteristic form in Definition \ref{def:char} satisfies condition (1) by Proposition \ref{prop:func}, (2) by definition, and (3) by Proposition \ref{prop:IItoI}. Uniqueness follows from conditions (1) and (2)
together with Lemma \ref{lem:glue}.  
\end{proof}

\begin{prop}
    When $q=1$, the characteristic form in Theorem \ref{main} coincides with the characteristic form defined by Matsuda \textup{\cite{Ma97}} and Yatagawa \textup{\cite{Ya17}} in equal characteristic and by Saito \textup{\cite{Sa23}} in mixed characteristic. 
\end{prop}

\begin{proof}
It suffices to show that the classical characteristic form satisfies the conditions (1) and (2) in Theorem \ref{main}. In the equal characteristic case, these follow from the explicit description in terms of Witt vectors. In the mixed characteristic case, (1), (2) follow from \cite[(4.19)]{Sa23} and \cite[Proposition 4.2]{O25}, respectively.  
\end{proof}

\begin{remark}
    For a character $\chi\in H^1(K)$, let 
    \[
    \ch_n(\chi)=\frac{s_{\mathbf{x}}(\alpha)+\beta w\pi}{\pi^n}
    \]
    where $\alpha\in \Omega^1_k$, $\beta\in k^{1/p}$. 
    In \textup{\cite[Remark 2.4]{O25}}, it is expected that $\beta\in k$ when $p\ne 2$. Proposition \textup{\ref{prop:mix}} gives an affirmative answer to this question. 
\end{remark}

\begin{remark}\label{rmk:excep}
    If $q\ge 2$ and $p=2$, there is no family of injective homomorphisms
    \[
    \ch_{2}\colon \gr'_{2} H^q(K)\lra \frakm^{-2}_K/\frakm^{-1}_K\otimes_k \bigwedge^q H_1(L_{k^{1/2}/\calO_K})
    \]
    satisfying \textup{(1)}. 
    For example, we consider the case $q=2$. Let $k=\mathbf{F}_2(x,y)$ and $K=k((\pi))$. Let $\chi=\delta_1(xdy/\pi^2)$. 
    Then we have 
    \[
    \rsw_2(\chi)=\frac{xyd\log x\wedge d\log y}{\pi^2}
    \]
     and $\dt(\chi)=2$. 
    Suppose that such a family of injective homomorphisms exists. Write
    \[
    \ch_{2}(\chi)=\frac{adx\wedge dy+bdx\wedge d\pi+cdy\wedge d\pi}{\pi^2}
    \]
    where $a,b,c\in k^{1/2}$. 
Let $L_1=k(\sqrt{x},y)((\pi))$, $L_2=k(x,\sqrt{y})((\pi))$ and $L_3=k(x,y,\sqrt{xy})((\pi))$. Then
$\chi|_{L_1}=\delta_1(d(xy/\pi^2))=0$, $\chi|_{L_2}=0$, so \textup{(1)} shows that $b=c=0$. 
We have $\chi|_{L_3}=\delta_1(\sqrt{xy}d\log y/\pi)$, so
\[
\rsw_1(\chi|_{L_3})=\frac{d\sqrt{xy}\wedge d\log y+\sqrt{xy}d\log y\wedge d\log \pi}{\pi}
\]
and $\dt(\chi|_{L_3})=2$. However, \textup{(1)} shows that $\ch_2(\chi|_{L_3})=0$ since $d(xy)=xdy+ydx=0$. This contradicts the injectivity of the characteristic form.

\end{remark}
\section{Global theory}

\subsection{Frobenius--Witt differentials}

We recall the notion of Frobenius--Witt differentials defined by Saito \cite{Sa22}. 

\begin{definition}
    Let $A$ be a ring and $M$ be an $A$-module. A map $w\colon A\to M$ is called an FW-derivation if it satisfies the following properties:
    \begin{enumerate}
        \item $w(a+b)=w(a)+w(b)-\frac{(a+b)^p-a^p-b^p}{p}\cdot w(p)$
        \item $w(ab)=a^pw(b)+b^pw(a)$
    \end{enumerate}
\end{definition}

Let $(F\Omega_A^1,w)$ denote the universal pair consisting of an
$A$-module and an FW-derivation $w\colon A\to F\Omega_A^1$. Let $F\Omega^q_A$ denote the $q$-th exterior power of $F\Omega^1_A$. 

We recall the following regularity criterion
\cite[Theorem 4.5 and Remark 4.6]{Ta26}.
Let $A$ be a Noetherian local ring of dimension $d$ with
residue field $k$ of characteristic $p>0$.
Assume that $[k:k^p]=p^c<\infty$ and that $A/pA$ is $F$-finite.
Then $A$ is regular if and only if $F\Omega_A^1$ is a free
$A/pA$-module of rank $d+c$.
Note that the latter finiteness assumption is 
satisfied if $A$ is excellent.

The module $F\Omega^1_A$ has the following relation with the cotangent complex. 

\begin{prop}[{\cite[Corollary 4.12]{Sa22}}]\label{prop:FWcot}
Let $A$ be a local ring with residue field $k$ of characteristic $p>0$. Let $k\to k=k'$ be the Frobenius and let $L_{k'/A}$ denote the cotangent complex. Then, the canonical morphism $F\Omega^1_A\otimes_A k\to H_1(L_{k'/A})$ is an isomorphism.
\end{prop}

For the global theory, we use the following twist of the characteristic form.

\begin{definition}
    Let $n\geq 2$ and assume that $q=1$ or $(p,n)\neq(2,2)$.
Let $K$ be a henselian discrete valuation field with
valuation ring $A$ and residue field $k$ of
characteristic $p>0$.
Let $\chi\in\mathrm{fil}'_nH^q(K)$. The twisted characteristic form of $\chi$, denoted by $\ch'_n(\chi)$, is the composition
    \[
\frakm^{pn}_K/\frakm_K^{pn+1}\cong F_k^*(\frakm^n_K/\frakm^{n+1}_K)\xrightarrow{F_k^*\ch_n(\chi)} \bigwedge^q H_1(L_{k^{1/p}/A})\otimes_{k^{1/p}} k\cong F\Omega^q_A\otimes_A k
    \]
    where $F_k$ denotes the Frobenius map on $k$ and $k^{1/p}\to k$ is the $p$-th power map. 
\end{definition}

\subsection{Integrality}

Let $X$ be a regular excellent scheme and let $E$ be a simple normal crossing divisor
on $X$. Let $D=E_{\red}$ with irreducible components $D_1,\dots,D_r$. 
Let $j\colon U\to X$ be the inclusion of the complement
of $D$. Assume that $U$ is a scheme over $\mathbf Q$ or a smooth scheme over a field of positive characteristic.
Let $\xi_i$ be the generic point of $D_i$ and let $K_i$ be the fraction field of the completion of the local ring of $X$ at $\xi_i$. 
Let $\chi\in H^q(U, \Q/\Z(q-1))$. Let $\chi|_{K_i}\in H^q(K_i)$ be the pullback of $\chi$ and put $n_i=\sw(\chi|_{K_i})$. 
If $\ch k(\xi_i)=0$, then
$\sw(\chi|_{K_i})=0$, and we put
$\dt(\chi|_{K_i})=1$. We define the Swan divisor of $\chi$ to be
\[
R_{\chi}=\Sw(\chi)=\sum_{1\le i\le r} n_i D_i
\]
and let $Z_{\chi}$ be the support of $R_{\chi}$. Assume that $Z_\chi\subset X_{\mathbf F_p}$ and that
$[k(x):k(x)^p]<\infty$ for every $x\in Z_\chi$.

The following theorem of Kato states the integrality of the refined Swan conductor.

\begin{thm}[{\cite[Theorem 7.1, Proposition 7.3]{Ka89}}]\label{thm:swanintegrality}
    Let $A$ be an excellent regular local ring of dimension $d$ with fraction field $K$ and with residue field $k$ of characteristic $p > 0$. 
We assume $[k:k^p]=p^c<\infty$. 
Let $(\pi_i)_{i=1,\dots, d}$ be a regular system of parameters of $A$, and let $K_i$ be the local field at the prime ideal generated by $\pi_i$. 
We fix an integer $r$ satisfying $1\le r\le d$. Let $X=\Spec A$ and let $D_i$ be the
divisor on $X$ defined by $\pi_i$.
Let $U$ be the complement of $D=\bigcup_{i=1}^r D_i$.
Let $\chi$ be an element in $H^q(U)$ and put $n_i=\sw(\chi|_{K_i})$. For each $j$ with $n_j>0$, write
\[
\rsw(\chi|_{K_j})=\frac{\omega_j}{\pi_1^{n_1}\cdots \pi_r^{n_r}} 
\]
with $\omega_j\in \Omega^{q}_A(\log D)\otimes_A{\Frac(A/\pi_j)}$. Then, we have the following properties:
\begin{enumerate}[label=\textup{(\arabic*)}]
\item For any $j$ with $n_j>0$, $\omega_j$ is contained in $\Omega^q_A(\log D)\otimes_A A/\pi_j$. 
\item For any $j,j'$ with $n_j,n_{j'}>0$, the images of $\omega_j$ and $\omega_{j'}$ in 
$\Omega_A^q(\log D)\otimes_A A/(\pi_j,\pi_{j'})$ are equal.
\end{enumerate}
\end{thm}

By Theorem \ref{thm:swanintegrality}, there exists a unique global section
 \[
\rsw(\chi)\in \Gamma(Z_\chi, \Omega^q_X(\log D)(R_{\chi})|_{Z_\chi})
\] 
whose germ at $\xi_i$ is $\rsw(\chi\vert_{K_i})$ for every $i$ with $n_i>0$.

Before proving the integrality of the characteristic form, we prove two elementary lemmas.

\begin{lemma}\label{lem:integrality}
Let $V$ be a vector space over a field $k$ with basis
$e_1,e_2,f_1,\dots, f_c$. Let $2\leq q\leq c+2$.
For each subset $S\subset\{1,\ldots,c\}$ of cardinality $q-2$,
let $V_S$ be the subspace spanned by $e_1,e_2, f_i$ for $i\in S$. Let $g\colon\{1,\dots,c\}-S\to \{0,1,2\}$ be a map.
Let $T_{S,g}\colon V\to V_S$ be the linear map that restricts to the identity on
$V_S$ and sends $f_i$ to $e_{g(i)}$ for each $i\notin S$ where $e_0=0$.
Then, we have 
\[
\bigcap_{S,g}\Ker(\bigwedge^qT_{S,g}\colon \bigwedge^qV\to \bigwedge^qV_S)=0
\]
\end{lemma}

\begin{proof}
We identify $\bigwedge^q V_S$ with $k$ by sending
$f_S\wedge e_1\wedge e_2$ to $1$.
We also denote by $T_{S,g}$ the induced map on
exterior powers.

Let $f_I=\wedge_{i\in I} f_i$. 
Suppose that 
\[
\omega=\sum_{|I|=q-2} a_If_I\wedge e_1\wedge e_2+\sum_{|I|=q-1} b_If_I\wedge e_1+\sum_{|I|=q-1} c_If_I\wedge e_2+\sum_{|I|=q} d_If_I\in\bigwedge^q V
\]
is contained in \[
\bigcap_{S,g}\Ker(\bigwedge^qT_{S,g}\colon \bigwedge^qV\to \bigwedge^qV_S). 
\]
For $I$ with $|I|=q-2$, let $g_0\colon \{1,\dots,c\}-I\to \{0,1,2\}$ be the map sending all elements to 0. Then we have 
$T_{I,g_0}(\omega)=a_I$, so $a_I=0$. 

For $I$ with $|I|=q-1$, fix $S\subset I$ with $\{s\}=I-S$. Let $g_{s}\colon \{1,\dots,c\}-S\to \{0,1,2\}$ be the map sending $s$ to 2 and other elements to 0. Then we have 
$T_{S,g_{s}}(\omega)=a_S\pm b_I$, so $a_S\pm b_I=0$. Since $a_S=0$, we have $b_I=0$. Similarly, we have $c_I=0$. 

For $I$ with $|I|=q$, fix $S\subset I$ with $\{s,t\}=I-S$. Let $g_{s,t}\colon \{1,\dots,c\}-S\to \{0,1,2\}$ be the map sending $s$ to 1, $t$ to 2 and other elements to 0. Then we have 
$T_{S,g_{s,t}}(\omega)=\pm d_I$. Hence we have $d_I=0$. 
\end{proof}

\begin{lemma}\label{lem:specialization}
Let $V$ be a vector space over a field $k$ with basis
$e,f_1,\ldots,f_c$. Let $1\leq q\leq c+1$.
For each subset $S\subset\{1,\ldots,c\}$ of cardinality $q-1$,
let $V_S$ be the subspace spanned by $e, f_i$ for $i\in S$. Let $g\colon\{1,\dots,c\}-S\to \{0,1\}$ be a map.
Let $T_{S,g}\colon V\to V_S$ be the linear map that restricts to the identity on
$V_S$ and sends $f_i$ to $e_{g(i)}$ for each $i\notin S$ where $e_0=0$ and $e_1=e$.
Then, we have 
\[
\bigcap_{S,g}\Ker(\bigwedge^qT_{S,g}\colon \bigwedge^qV\to \bigwedge^qV_S)=0
\]
\end{lemma}

\begin{proof}
    The proof is similar to that of Lemma \ref{lem:integrality}. 
\end{proof}

\begin{thm}\label{thm:int}
Let $A$ be an excellent regular local ring of dimension $d$ with fraction field $K$ and with residue field $k$ of characteristic $p > 0$. We assume $[k:k^p]=p^c<\infty$. Let $(\pi_i)_{i=1,\dots, d}$ be a regular system of parameters of $A$, and let $K_i$ be the local field at the prime ideal generated by $\pi_i$. 
We fix an integer $r$ satisfying $1\le r\le d$. 
Let $X=\Spec A$ and let $D_i$ be the
divisor on $X$ defined by $\pi_i$.
Let $U$ be the complement of $D=\bigcup_{i=1}^r D_i$. Let $\chi$ be an element in $H^q(U)$ and $\chi|_{K_i}$ be the pullback of $\chi$ by $\Spec K_i\to U$. Let $m_i = \dt(\chi|_{K_i})$. 
Assume that $q=1$ or that $(p,m_i)\ne(2,2)$
for every $i$.

For $1\le j\le r$ satisfying $m_j>1$, let
\[
\ch'_{m_j}(\chi|_{K_j})=\frac{\omega_j}{\pi_1^{pm_1}\cdots \pi_r^{pm_r}}
\]
where $\omega_j\in F\Omega^q_A\otimes _A {\Frac(A/(\pi_j))}$. Then, we have the following properties:
\begin{enumerate}[label=\textup{(\arabic*)}]
\item For any $j$ with $m_j>1$, $\omega_j$ is contained in $F\Omega^q_A\otimes_A {A/\pi_j}$. 
\item For any $j,j'$ with $m_j,m_{j'}>1$, the images of $\omega_j$ and $\omega_{j'}$ in 
$F\Omega_A^q\otimes_A A/(\pi_j,\pi_{j'})$ are equal.
\end{enumerate}
\end{thm}
\begin{proof}
The case $q=1$ is proved in \cite[Theorem 2.5]{O25}. 
Assume $q \geq 2$ and put $R_j=A/(\pi_j)$.
Since $F\Omega_A^q \otimes_A R_j$ is a free $R_j$-module
and $R_j$ is normal, it suffices for (1) to show that
$\omega_j \in F\Omega_A^q \otimes_A (R_j)_{\frakq}$
for every prime ideal $\frakq$ of height one in $R_j$.
Replacing $A$ by its localization at the inverse image
of $\frakq$ in $A$, we are reduced to the case
$\dim A=2$.
For (2), it suffices to check the equality at the generic
point of $D_j \cap D_{j'}$, since
$F\Omega_A^q \otimes_A A/(\pi_j,\pi_{j'})$
is a free $A/(\pi_j,\pi_{j'})$-module.
Thus, we may assume that $\dim A=2$, $j=1$, $j'=2$.

 Let $\mathbf{x}=\{x_1,\dots, x_c\}$ be a lifted $p$-basis. 
Let $S$ be a subset of $\{1,\dots,c\}$ with $|S|=q-2$. Let $B_{\mathbf{x},S}$ be the localization of 
\[
 A[X_{m}\mid m\notin S]/(X_{m}^p-x_{m}\mid m\notin S)
 \]
at $(\pi_1,\pi_2)$. 

(1) 
Let $V=F\Omega^1_A\otimes_A k$, $e_i=w\pi_i$ and $f_i=wx_i$. For $g\colon \{1,\dots,c\}-S\to \{0,1,2\}$, let 
 \[
 \mathbf{x}_{g}=\{x_i\mid i\in g^{-1}(0)\cup S\}\cup \{x_i-\pi_1\mid i\in g^{-1}(1)\}\cup\{x_i-\pi_2\mid i\in g^{-1}(2)\}. 
 \]
 Then the natural map $F\Omega^1_A\otimes_A k\to F\Omega^{1}_{B_{\mathbf{x}_g,S}}\otimes_{B_{\mathbf{x}_g,S}} k_S$ where $k_S=k(\overline{x_m}^{1/p}\mid m\notin S)$ induces $T_{S,g}$ in Lemma \ref{lem:integrality}. 

 Now fix $\mathbf{x}$ and $S$. Let $r=2$. Let $L'_1, L'_2$ be the local fields at the prime ideals $(\pi_1),(\pi_2)$, respectively. We have 
 \[
\ch'_{m_1}(\chi|_{L'_1})
=
\frac{a'_{\mathbf x,S}|_{B_{\mathbf x,S}}
wx_S\wedge w\pi_1\wedge w\pi_2}
{\pi_1^{pm_1}\pi_2^{pm_2}}
\]
where $a'_{\mathbf x,S}$ is the coefficient of
$wx_S\wedge w\pi_1\wedge w\pi_2$ in $\omega_1$.
Similarly, we have $\sw(\chi|_{L'_2})\le m_2-1$.
We have $\rsw_{m_1}(\chi|_{L'_1})=0$, so $\sw(\chi|_{L'_1})\le m_1-1$. 
Hence if we write 
\[
\rsw_{m_1-1}(\chi|_{L'_1})=\frac{\alpha+a_{\mathbf{x},S}dx_S\wedge d\log\pi_1\wedge d\log\pi_2}{\pi_1^{m_1-1}\pi_2^{m_2-1}}
\]
for some $\alpha$, then we have $a'_{\mathbf{x},S}|_{B_{\mathbf{x},S}}=a_{\mathbf{x},S}^p$.
Theorem \ref{thm:swanintegrality} shows that $a_{\mathbf{x},S}\in B_{\mathbf{x},S}/(\pi_1)$ for any $\mathbf{x}$ and for any $S$. 

Let $a$ be the smallest nonnegative integer such that $\pi_2^a\omega_1\in F\Omega^q_A\otimes_A A/(\pi_1)$. If $a>0$, then $\pi_2^a\omega_1\ne 0\in F\Omega^q_A\otimes_A k$. 
Applying the above argument to $\mathbf{x}_g$
for every $g$, we obtain a contradiction
by Lemma \ref{lem:integrality}. The case $r=1$ is similar.

(2)  Fix $\mathbf{x}$ and $S$. Let $L'_1, L'_2$ be the local fields at the prime ideals $(\pi_1),(\pi_2)$, respectively. We have 

\[
\ch'_{m_1}(\chi|_{L'_1})=\frac{a'_{\mathbf{x},S}|_{B_{\mathbf{x},S}}wx_S\wedge w\pi_1\wedge w\pi_2}{\pi_1^{pm_1}\pi_2^{pm_2}}
\]

\[
\ch'_{m_2}(\chi|_{L'_2})=\frac{b'_{\mathbf{x},S}|_{B_{\mathbf{x},S}}wx_S\wedge w\pi_1\wedge w\pi_2}{\pi_1^{pm_1}\pi_2^{pm_2}}
\]
and $\rsw_{m_1}(\chi|_{L'_1})=\rsw_{m_2}(\chi|_{L'_2})=0$, so $\sw(\chi|_{L'_1})\le m_1-1$ and $\sw(\chi|_{L'_2})\le m_2-1$. 
Hence if we write 
\[
\rsw_{m_1-1}(\chi|_{L'_1})=\frac{\alpha+a_{\mathbf{x},S}dx_S\wedge d\log\pi_1\wedge d\log\pi_2}{\pi_1^{m_1-1}\pi_2^{m_2-1}}
\]

\[
\rsw_{m_2-1}(\chi|_{L'_2})=\frac{\beta+b_{\mathbf{x},S}dx_S\wedge d\log \pi_1\wedge d\log \pi_2}{\pi_1^{m_1-1}\pi_2^{m_2-1}}
\]
for some $\alpha,\beta$, then we have $a'_{\mathbf{x},S}|_{B_{\mathbf{x},S}}=a_{\mathbf{x},S}^p$ and $b'_{\mathbf{x},S}|_{B_{\mathbf{x},S}}=b_{\mathbf{x},S}^p$. 
By Theorem \ref{thm:swanintegrality}, we have $\overline{a_{\mathbf x,S}}
=\overline{b_{\mathbf x,S}}\in k_S$. Applying the above argument to $\mathbf x_g$
for every $g$, we obtain $\omega_1=\omega_2\in F\Omega^{q}_A\otimes_A k$ by Lemma \ref{lem:integrality}.  

\end{proof}

Let $m_i=\dt(\chi|_{K_i})$. We define the total dimension divisor of $\chi$ to be
\[
R'_{\chi}=\Dt(\chi)=\sum_{1\le i\le r} m_i D_i
\]

\begin{cor}\label{cor:globalchar}
Assume that $q=1$ or that $(p,m_i)\ne(2,2)$
for every $i$.
There exists a unique global section
    \[
    \ch'(\chi)\in \Gamma(Z_{\chi}, F\Omega^q_X(pR'_{\chi})|_{Z_{\chi}})
    \]
    whose germ at $\xi_i$ is equal to the twisted characteristic form
    \[
\frakm_{K_i}^{pm_i}/\frakm_{K_i}^{pm_i+1}\longrightarrow\bigwedge^qH_1(L_{k_i^{1/p}/\calO_{K_i}})\otimes_{k_i^{1/p}} k_i\lra F\Omega^q_{\calO_{K_i}}\otimes_{\calO_{K_i}} k_i
\]
for every $i$ with $m_i>1$.
\end{cor}

\begin{remark}
In equal characteristic, R\"ulling and Saito
also defined a characteristic form in the framework
of reciprocity sheaves \textup{\cite[Definition 4.10]{RS22}}.
For $q\geq 2$, the author does not know whether their
characteristic form agrees with the one defined in this paper.
\end{remark}

\subsection{Functoriality}
\begin{definition}
We say that $(X,U,\chi)$ is strongly clean at $x\in X$
if one of the following conditions is satisfied:
\begin{enumerate}
    \item $x\notin Z_\chi$.
    \item $x\in Z_\chi$ and for every $D_i$ containing
    $x$ with $\sw_i(\chi)>0$,
    the image of at least one coefficient
    $\omega_{i,I}$ in $\Omega^{q-|I|}_{k(x)}$
    is nonzero, where we write
    \[
    \rsw_{D_i}(\chi)=
    \frac{\sum_{I\subset\{1,\ldots,r\}}
    \omega_{i,I}\wedge
    \bigwedge_{j\in I}d\log\pi_j}{\pi_1^{n_1}\cdots\pi_r^{n_r}}
    \]
    with $\omega_{i,I}\in
        \Omega^{q-|I|}_{\mathcal O_{D_i,x}}$ and $
        n_j=\sw_j(\chi)$. Here, $D_1,\ldots,D_r$ are the irreducible components
of $D$ passing through $x$, with local equations
$\pi_1,\ldots,\pi_r$, respectively.
\end{enumerate}
We say that $(X,U,\chi)$ is strongly clean
if it is strongly clean at every closed point $x\in X$.
\end{definition}

\begin{prop}
    Let $f\colon Y\to X$ be a smooth morphism of excellent regular schemes. Let $D$ be a  reduced simple normal crossing divisor on $X$ and $E=Y\times_X D$. Let $U$ be the complement of $D$ and $\chi\in H^q(U)$.
    Assume that $(X,U,\chi)$ satisfies the hypotheses of Corollary \textup{\ref{cor:globalchar}}. 
    Then, we have $R'_{f^*\chi}=f^*R'_\chi$ and 
    \[
    f^*\ch'(\chi)=\ch'(f^*\chi)\in \Gamma(Z_{f^*\chi},F\Omega^q_{Y}(pR'_{f^*\chi})|_{Z_{f^*\chi}}).
    \]
\end{prop}
\begin{proof}
    Let $E_{i,j}$ be an irreducible component of $f^{-1}(D_i)$. Let $\eta_{i,j}$ be the generic point of $E_{i,j}$. Let $L_{i,j}$ be the fraction field of
$\widehat{\mathcal O}_{Y,\eta_{i,j}}$.
Then $L_{i,j}/K_i$ has ramification index one
and a separable residue field extension. By Proposition \ref{prop:func} and Theorem \ref{thm:int}, the assertion follows.
\end{proof}

\begin{prop}\label{prop:blowup}
Let $X=\Spec A$ be the spectrum of an excellent regular local ring $A$ with residue field $k$ such that $\ch(k)=p>0$ and $[k:k^p]$ is finite. 
 Let $(\pi_i)_{i=1,\dots, d}$ be a regular system of parameters of $A$. Fix an integer $r$ satisfying $1\le r\le d$.
Let $D_i$ be a divisor on $X$ defined by $\pi_i$ and $U$ be the complement of $D=\cup_{i=1}^rD_i$. 
Let $\chi\in H^q(U)$.
  
  Let $X'\to X$ be the blow-up at the closed point. Let $\nu$ be the generic point of the exceptional divisor. Then we have 
  \[
  \dt_{\nu}(\chi)\le \sum_{i=1}^r\dt_i(\chi). 
  \]
 Here, $\dt_{\nu}(\chi)$ denotes the total dimension of the pullback of $\chi$ to the local field at $\nu$ and $\dt_i(\chi)=\dt(\chi|_{K_i})$. 
\end{prop}
\begin{proof}
  By \cite[Theorem 8.1]{Ka89}, the inequality  
  \[
  \sw_{\nu}(\chi)\le \sum_{i=1}^r\sw_i(\chi)
  \]
  holds, with equality if and only if $(X,U,\chi)$ is strongly clean.
  If there exists $i$ such that $\dt(\chi|_{K_i})=\sw(\chi|_{K_i})+1$, we have 
  \[
  \dt_{\nu}(\chi)\le \sw_{\nu}(\chi)+1\le \sum_{i=1}^r\sw_i(\chi)+1\le \sum_{i=1}^r\dt_i(\chi).
  \]
  Next, suppose that $\chi|_{K_i}$ is of type II for every $i$. If $(X,U,\chi)$ is not strongly clean, we have 
   \[
  \dt_{\nu}(\chi)\le  \sw_{\nu}(\chi)+1\le \sum_{i=1}^r\sw_i(\chi)= \sum_{i=1}^r\dt_i(\chi). 
  \]
  
  Suppose that $(X,U,\chi)$ is strongly clean. Let $n_i=\sw(\chi|_{K_i})=\dt(\chi|_{K_i})$. Then, $\chi|_{K_\nu}$ is of type II. Indeed, choose $j$ with $n_j\ge 1$ and write
\[
\rsw(\chi|_{K_j})=\frac{\alpha}{\pi_1^{n_1}\cdots  \pi_r^{n_r}},
\]
where $\alpha \in \Omega^q_{A/\pi_j}$. Then we have 
\[
\rsw(\chi|_{K_\nu})=\frac{\ol{\alpha}}{\pi_1^{n_1}\cdots  \pi_r^{n_r}}
\]
where $\ol{\alpha}$ is the image of $\alpha$ under $\Omega^q_{A/\pi_j}\to \Omega^q_{k}$ by \cite[Theorem 8.1]{Ka89}. Hence 
 \[
  \dt_{\nu}(\chi)=  \sw_{\nu}(\chi)= \sum_{i=1}^r\sw_i(\chi)= \sum_{i=1}^r\dt_i(\chi). 
  \]
  \end{proof}

\begin{prop}\label{prop:sp}
Let $X=\Spec A$ be the spectrum of an excellent regular local ring $A$ with residue field $k$ such that $\ch(k)=p>0$ and $[k:k^p]=p^c$ is finite. 
 Let $(\pi_i)_{i=1,\dots, d}$ be a regular system of parameters of $A$. Let $D$ be a divisor on $X$ defined by $\frakp=(\pi_1)$ and $U$ be the complement of $D$. 
Let $\chi$ be an element in $H^q(U)$. Put $n=\dt_{\frakp}(\chi)$
and assume that $n\ge 2$. Suppose that $q=1$ or $(p,n)\neq(2,2)$.
 
 Let $\frakq=(\pi_2,\dots,\pi_d)\in \Spec(A)_1$.  Let $\chi|_{\mathfrak q}$ denote the pullback of $\chi$
by the natural morphism
$\Spec\Frac(\widehat{A/\frakq})
\longrightarrow U$.

\begin{enumerate}
    \item We have 
 \[
\dt(\chi|_{\frakq})\le\dt_\frakp(\chi). 
 \]
\item If $\dt(\chi|_{\frakq})=\dt_{\frakp}(\chi)=n$, the image of $\pi_1^{pn}\ch'(\chi)$ under the map $F\Omega^q_{A}\otimes_A k\to F\Omega_{A/\frakq}^q\otimes_{A/\frakq} k$ is equal to $\pi^{pn}_1\ch'(\chi|_{\frakq})$. 
\end{enumerate}

\end{prop}
    \begin{proof}
(1) By \cite[Theorem 9.1]{Ka89}, we have 
  \[
  \sw(\chi|_{\frakq})\le \sw_{\frakp}(\chi)
  \]
  with equality if and only if $(X, U,\chi)$ is strongly clean. 
  If $\chi$ is of type I, we have 
  \begin{equation}\label{specializationI}
  \dt(\chi|_{\frakq})\le \sw(\chi|_{\frakq})+1\le \sw_{\frakp}(\chi)+1\le \dt_{\frakp}(\chi). 
  \end{equation}
If $\chi$ is of type II and $(X,U,\chi)$ is strongly clean, $\chi|_{\frakq}$ is of type II. 
Hence we have 
 \[
  \dt(\chi|_{\frakq})= \sw(\chi|_{\frakq})= \sw_{\frakp}(\chi)=\dt_{\frakp}(\chi). 
  \]
If $\chi$ is of type II and $(X,U,\chi)$ is not strongly clean, we have 
 \[
  \dt(\chi|_{\frakq})\le \sw(\chi|_{\frakq})+1\le  \sw_{\frakp}(\chi)=\dt_{\frakp}(\chi). 
  \]

(2) Let $\pi_1=\pi$. Fix a lifted $p$-basis $\mathbf{x}=(x_1,\dots, x_c)$. Let $S$ be a subset of $\{1,\ldots,c\}$
of cardinality $q-1$. For $g\colon \{1,\dots,c\}-S\to \{0,1\}$, let 
 \[
 \mathbf{x}_{g}=\{x_i\mid i\in g^{-1}(0)\cup S\}\cup \{x_i-\pi_1\mid i\in g^{-1}(1)\}. 
 \]

Let $B_{\mathbf{x},S}$ be the localization of 
\[
A[Y_2,\ldots,Y_d,X_m\mid m\notin S]/
 (Y_i^p-\pi_i, X_m^p-x_m\mid 2\le i\le d, m\notin S)
 \]
at the prime ideal $(\pi,Y_2,\ldots,Y_d)$.
Put $\mathfrak q_S=(Y_2,\ldots,Y_d)$ and
$k_S=k(\bar x_m^{1/p}\mid m\notin S)$.
The natural map
\[
F\Omega^1_{A/\mathfrak q}\otimes_{A/\mathfrak q} k
\longrightarrow
F\Omega^1_{B_{\mathbf{x}_g,S}/\frakq_S}
\otimes_{B_{\mathbf{x}_g,S}/\frakq_S} k_S
\]
induces the map $T_{S,g}$ in Lemma \ref{lem:specialization}.

Let $V_{\mathbf{x},S}$ be $U\times_{\Spec A}\Spec B_{\mathbf{x},S}$. 
Since the image of
$\Omega^1_{\Frac(A/(\pi))}$
in
$\Omega^1_{\Frac(B_{\mathbf{x},S}/(\pi))}$
is spanned by $d\bar x_j$ for $j\in S$,
the Swan conductor at $(\pi)$ is at most $n-1$.
We have 
\[
\ch_n(\chi|_{V_{\mathbf{x},S}})=\frac{b_{\mathbf{x},S} wx_S\wedge w\pi}{\pi^n}
\]
and 
\[
\rsw_{n-1}(\chi|_{V_{\mathbf{x},S}})=\frac{\alpha+b_{\mathbf{x},S} dx_S\wedge d\log \pi}{\pi^{n-1}}
\]
for some $\alpha\in\Omega^q_{B_{\mathbf{x},S}/(\pi)}$
and $b_{\mathbf x,S}\in B_{\mathbf x,S}/(\pi)$. 
By \cite[Theorem 9.1]{Ka89}, we have 
\[
\rsw_{n-1}(\chi|_{\frakq_S})=\frac{\overline{\alpha}+\overline{b_{\mathbf{x},S}}dx_S\wedge d\log \pi}{\pi^{n-1}}. 
\]
Then we have 
\[
\ch_{n}(\chi|_{\frakq_S})=\frac{\overline{b_{\mathbf{x},S}} wx_S\wedge w \pi}{\pi^{n}}. 
\]
Taking Frobenius twists, we obtain the same coefficient
$\bar b_{\mathbf{x},S}^{p}$.
Applying the above argument to $\mathbf{x}_g$ for
every $g$, we obtain the assertion by Lemma \ref{lem:specialization}.
\end{proof}

\end{document}